\documentclass[a4paper,11pt]{article}

\usepackage{array}
\usepackage{cancel}
\usepackage[british]{babel}
\usepackage{pifont,subfigure,graphicx}
\usepackage{caption}
\usepackage[colorlinks, linkcolor=black,citecolor=blue,urlcolor=blue]{hyperref}
\usepackage{url}
\usepackage{amsthm,amsmath,amssymb,amsfonts,mathrsfs,amsfonts,amstext,amsopn}
\usepackage{mathtools}
\usepackage{tikz}
\usepackage[normalem]{ulem}
\usepackage{hhline}
\usepackage[version=3]{mhchem}
\usepackage{texdraw}
\usepackage{extarrows}
\usepackage{bbm}
\usepackage{enumitem}
\usepackage[all]{xy}

\usepackage{tikz-cd}
\usepackage{adjustbox}

\usepackage[tableposition=top]{caption}
\usepackage{longtable}
\usepackage{pgfplots}
\pgfplotsset{compat = newest}
\usetikzlibrary{decorations.fractals}
\usetikzlibrary{positioning}
\usetikzlibrary{arrows}

\usepackage{algorithm}
\usepackage{algorithmic}

\newcommand{\tS}{\text{S}}
\newcommand{\om}{\omega}

\newcommand{\N}{\mathbb{N}}
 \newcommand{\Z}{\mathbb{Z}}

\newcommand{\R}{\mathbb{R}}
\newcommand{\PP}{\mathbb{P}}

\newcommand{\cF}{\mathcal{F}}
\newcommand{\cC}{\mathcal{C}}
\newcommand{\cR}{\mathcal{R}}

 \newcommand{\cT}{\Omega}
 \newcommand{\si}{{\sf i}}
 
\newcommand{\sB}{{\beta}}
 \newcommand{\sA}{{\alpha}}
 \newcommand{\sD}{\delta}
\newcommand{\sE}{\epsilon}
\newcommand{\sG}{{\gamma}}

\newcommand\white[1]{\textcolor{white}{#1}}

\allowdisplaybreaks
\makeatletter
\newcommand{\thickhline}{
    \noalign {\ifnum 0=`}\fi \hrule height 1pt
    \futurelet \reserved@a \@xhline
}
\newcolumntype{"}{@{\hskip\tabcolsep\vrule width 1pt\hskip\tabcolsep}}
\makeatother

\numberwithin{equation}{section}

 \theoremstyle{plain}

 \newtheorem{theorem}{Theorem}[section]
      \newtheorem{lemma}[theorem]{Lemma}
      \newtheorem{proposition}[theorem]{Proposition}
      \newtheorem{corollary}[theorem]{Corollary}

\theoremstyle{definition}
\newtheorem{definition}{Definition}
\newtheorem{example}{Example}

\begin{document}

\title{Quasi-Stationary Distributions on $\N$}

\author{Carsten Wiuf$^{1}$\footnotemark[1], Chuang Xu$^{2}$, Mads Christian Hansen$^{1}$}
\date{\today}

\maketitle

\begingroup
\renewcommand{\thefootnote}{\arabic{footnote}}
\footnotetext[1]{Department of Mathematical Sciences, University of Copenhagen, Universitetsparken 5, 2100 Copenhagen, Denmark.}
\footnotetext[2]{Department of Mathematics, University of Hawai'i at M\={a}noa, Honolulu, 96822, HI, US.}
\endgroup

\begingroup
\renewcommand{\thefootnote}{\fnsymbol{footnote}}
\footnotetext[1]{Corresponding author: wiuf@math.ku.dk}
\endgroup

  \begin{abstract}
Quasi-stationary distributions (QSD) are used to study transient dynamics of population processes in various fields such as ecology, epidemiology, cellular biology and chemistry. In this paper, we characterize  QSDs of  a class of continuous-time Markov chains (CTMCs) on the non-negative integers in terms of finitely many generating terms by a recursive formula. In addition, we characterize Kingman's parameter $\theta_K$ as the limit of a decreasing sequence $\theta_n$, $n\ge 1,$ such that $\theta_n$ is the smallest (positive) zero of a polynomial with degree  increasing with $n$, similarly 
to Karlin and McGregor's characterization of $\theta_K$ in the case of birth-death processes. We prove that $\theta_K>0$ and that there exists a QSD for $\theta_K$.
Furthermore, we give a condition for the existence of at most one QSD for a given $0<\theta\le\theta_K$ and show how this condition can be used to compute the QSD numerically.   Besides, assuming independence of the hitting time and the hitting state under a probability measure $\nu$, we show that the hitting time follows an exponential law if and only if $\nu$ is  quasi-stationary, provided the number of exit states equals the number of generating terms. The main results   generalize the known results for one-dimensional birth-death processes. To demonstrate the applicability of the remain results, we include a good number of examples.
\medskip

\noindent\textbf{Disclosure of AI use.} The examples in Appendix \ref{app:extTwo} and \ref{app:twoInv} are generated in part with the help of AI. The remaining part of the paper is created entirely by the authors.
\end{abstract}
 
\color{black}
 
{
  \hypersetup{linkcolor=black}
  \tableofcontents
}


 \section{Introduction}

 This paper is concerned with quasi-stationary distributions (QSDs) on $\N_0$ for a specific class of continuous time Markov chains (CTMCs), characterised   by a finite, but otherwise arbitrary, set of jump vectors.  A QSD describes the long time behaviour of the CTMC before absorption.
 Examples  arise    in ecology, epidemiology, cellular biology and chemistry. We follow the notation of \cite{kelly1983invariant}.
 
 Let  $(X_t)_{t\ge 0}$ be a CTMC  on $\N_0$ that eventually is absorbed into a trapping set $A\subseteq\N_0$. A  probability distribution $\nu$   with support on  $A^c=\N_0\!\setminus\! A$ is a QSD for   $(X_t)_{t\ge 0}$, if  
$$\PP_\nu(X_t\in B\, |\, t<\tau_A)=\nu(B),\quad B\subseteq A^c,\quad\text{for all}\quad t\ge 0,$$
 where $ \tau_A=\inf\{t\ge0 \colon X_t\in A\}$ is the time until absorption (hitting time for $A$), and $\PP_{\nu}$ is the distribution of the process before absorption  with initial distribution $\nu$ \cite{QSD,general}.  An equivalent definition,  
 central to our work,  is   the existence of a left invariant probability measure with respect to   the  $q$-matrix $Q$ on $A^c$, provided a certain rate condition is fulfilled  \cite{JOR,nairPollett,pollettEquiv}. 
 
  The CTMCs we study are characterised by a finite set  of jump vectors $\Omega\subseteq\Z$, such that the propensity for the CTMC to make a jump of size $\om\in\Omega$   in state $n\in A^c$ is strictly positive, if and only if $n\ge\si_\om$ for some $\si_\om\in\N_0$. For birth-death (BD) processes, the set of jump vectors is $\{-1,1\}$, and $\si_{-1}$ and $\si_1$ might both be taken to be one. 
  
  In addition to the jump vector assumption, we  assume the CTMC has certain absorption and that the $q$-matrix is stable and conservative. These assumptions appear to be reasonable and common \cite{QSD}.  
In this context, we characterise recursively all left invariant probability measures $\nu$ of $Q$ on $A^c$ in terms of a finite number of generating terms $\nu(J)=(\nu(i_1),\ldots,\nu(i_d))$, $J=\{i_1,\ldots,i_d\}$, where $J$ is independent of the corresponding eigenvalue $-\theta\in\R$. That is to say, 
	\begin{equation}
	\label{eq:repr}
	\nu(n)=\sum_{j\in J}R_j(n,\theta)\nu(j),
	\end{equation}
	 where  
the coefficients $R_j(n,\theta)$ are given recursively, with a similar characterisation of right invariant vectors, 
$$x(n)=\sum_{j\in J'}S_j(n,\theta)x(j),$$   
(the sets $J$ and $J'$ might differ in cardinality and membership). Based on this and relying on Perron-Frobenius theory for infinite matrices \cite{KITCHENS,SENETA}, we prove the existence   of an extremal QSD for Kingman's parameter $\theta_K>0$ (also called the decay rate). Furthermore, we show the existence of a series of polynomials  of increasing degree, $ \rho_n(\theta)$, such that the smallest real root  is positive and  $\theta(n)\downarrow\theta_K$. Similarly, the existence   of a positive right invariant vector is proved with a similar characterisation. These results generalise results for BD processes, where the polynomials are  orthogonal  \cite{karlin}. In special cases of our setting, the polynomials $R_j(n,\theta)$, $n\in A^c$,  
and  $S_j(n,\theta)$, $n\in A^c$, form sequences of $d$-orthogonal polynomials  \cite{ISEGHEM,Maroni},  where $d$ is the number of elements of $J$ (resp. $J'$), extending the BD  case where $d=1$.

 We further introduce the notion of a $\theta$-regular invariant   measure and show that there can be at most one $\theta$-regular invariant measure for a given $0<\theta\le\theta_K$. If this is the case,   the generator of the invariant measure is characterised as the limit of a sequence of unique (after appropriate normalisation) kernel vectors of matrices determined by consecutive rows  of $R(n,\theta)=(R_{j_1}(n,\theta),\ldots,R_{j_d}(n,\theta)))$, for increasing $n$.  To determine the existence and the form/representation of a QSD for $0<\theta\le\theta_K$, we estimate the generator using this method.  The results are illustrated by numerical examples stemming from stochastic reaction network theory \cite{AK15,pollett,parsons,HWX}.
 
 Finally, we address a particular question: if $\nu$ is a QSD then the time until absorption is exponential $\PP(\tau_A>t)=e^{-\theta t}$, and $\tau_A$ and $X_{\tau_A}$ are independent random variables. To what extent is the reverse  statement true?
 Using the characterisation \eqref{eq:repr}, we show that the reverse statement is true provided there are $d$ exit states, states one-step away from absorption.  
        
  In an earlier publication \cite{HWX}, we addressed similar problems about characterization of stationary measures. Preliminary material is in \cite{hansenphd}. The complications met when going from stationary measures to QSDs and $\theta$-invariant measures are not trivial. The (unknown) parameter $\theta$ induces non-linearities and there is seemingly no straightforward connection between $\theta$-invariant measures for different parameter values. We therefore employ different techniques to solve similar problems in the two cases.

\section{The Setting}

\subsection{Prerequisites} 

For any pair of sets, such that $B\subseteq D$, we let $B^c=D\setminus B$ denote the 
complement of $B$ in $D$, $\#B$ the cardinality of $B$, and $\mathbbm{1}_B\colon D\to \{0,1\}$ the indicator function of   $B$.   For a set $U\subseteq \R$ and $x\in\R$, we define $U+x=\{y+x\colon y\in U\}$  to be the translation of $U$ by $x$. 
For $n,m\in\mathbb{N}\cup\{\infty\}$, $x=(x_i)_{i=1,\ldots,n}\in\R^n$   is said to be \emph{positive} (\emph{non-negative})  if $x_i>0$ ($x_i\ge0$ and $>0$ for at least one $i$) for   $i=1,\ldots,n$.  Hence, the zero vector is \emph{not} non-negative.  The one-norm of $x\in\R^n$ is denoted by $\|x\|_1$, the inner product between $x,y\in\R^n$ by $\langle x,y\rangle$,  and the transpose of a square matrix $M\in \R^n\times \R^m$   by $M^\intercal$.

 \subsection{QSDs and  invariance}\label{sub:QSD} 

We state assumptions and collect a number of results and properties of QSDs, invariant measures and vectors, that are used further  on. Primary sources of standard reference are \cite{QSD,A91}.  Specialised references, we in particular draw on, are \cite{Kingman63,JOR,nairPollett,JR1995}.   
  
   In the following,  $(X_t)_{t\ge 0}$ is a CTMC on a countable discrete state space $D\subseteq\N_0$, eventually  absorbed into $A\subseteq D$  \emph{with certainty}, hence the Markov chain is transient. Furthermore, we assume  $A^c=D\setminus A$ is an \emph{open} irreducible class,   and that the $q$-matrix is \emph{conservative} and \emph{stable}    on $D$ \cite{QSD}.  These assumptions are compatible with the main results of \cite{Kingman63,JR1995,nairPollett},
   which we draw on. Moreover, they  imply the  \emph{minimal solution} to the forward and the backward equations is \emph{honest} on $D$ \cite[proof of Thm 3.3(ii)]{HWX}, hence    the minimal solution is unique     and  is   determined by the $q$-matrix \cite[Thm 2.2]{A91}. In fact,   the assumptions of \cite[p46]{QSD}  and \cite{JOR} are fulfilled and we   rely on their results as well.

A probability measure $\nu$ on $A^c$ is a QSD for the process $(X_t)_{t\ge 0}$ absorbed at $A$, if for all measurable sets $B\subseteq A^c$,
\begin{equation}\label{eq:nuQSD}
\PP_\nu(X_t\in B\, |\, t<\tau_A)=\nu(B),\quad t\ge 0,
\end{equation}
 where $\tau_A=\inf\{t\ge0 \colon X_t\in A\}$ is the time until absorption into $A$, and $\PP_{\nu}$ is the distribution of the process before absorption  with initial distribution $\nu$ \cite{QSD}. 
  A QSD might not exist, and might not be unique    if it exists.

Let $P=(P_t)_{t\ge 0}$, $P_t=(p_{ij}(t))_{i,j\in A^c}$, be the family of   transition matrices  restricted to the state space $A^c$  for $(X_t)_{t\ge 0}$, and let $Q=(q_{ij})_{i,j\in A^c}$ be the corresponding $q$-matrix, also restricted to  $A^c$.   A   non-zero measure $\nu$  is said to be \emph{$\theta$-invariant for $P$}, if it is a \emph{left} eigenvector of $P_t$, $t\ge0$, in the   sense 
\begin{equation}\label{eq:Pinv}
\nu^\intercal P_t=e^{-\theta  t}\nu^\intercal \quad\text{for all}\quad  t\ge0,
\end{equation}
 for some $\theta\in\R$,    and    is said to be \emph{$\theta$-invariant for $Q$},  if
\begin{equation}\label{eq:Qinv}
\nu^\intercal Q=-\theta \nu^\intercal
\end{equation}
 for some $\theta\in\R$.    Kingman's parameter, also known as the    decay rate   of $p_{ij}(t)$, $i,j\in A^c$, is defined as:
 $$-\frac1t\log(p_{ij}(t))\to\theta_K \quad\text{as}\quad  t\to\infty.$$
The parameter always exists and is finite  and  independent of $i,j$  \cite{QSD,Kingman63}.  If $\theta_K>0$, then the Markov chain is transient, which is consistent with certain absorption \cite{A91}. 
 
 \begin{theorem}[Thm 3.3 and 4.1  in \cite{nairPollett}] 
 A probability measure $\nu=(\nu_i)_{i\in A^c}$ on $A^c$ is a QSD for $(X_t)_{t\ge 0}$,  if and only if  it is $\theta$-invariant  for $P$ for some $0<\theta\le\theta_K$,  if and only if  it is $\theta$-invariant for $Q$ for some $0<\theta\le\theta_K$, and
\begin{equation}\label{eq:thetaCond}
\theta=\sum_{i\in A^c}\sum_{j\in A} q_{ij}\nu_i. 
\end{equation}
\end{theorem}

  For $\theta<0$, it follows from straightforward evaluation in \eqref{eq:Pinv} that no QSD can exist as the one-norm of the right hand side in \eqref{eq:Pinv} is larger than one, while the opposite is the case for the left hand side, since $P_t$ is a substochastic matrix for every $t\geq0$. However, there might be an infinite measure solving \eqref{eq:Pinv} for $\theta<0$, see \cite[p79]{QSD} for the case of a BD process. For $\theta=0$, any non-negative solution is  a stationary measure on $A^c$ and  \eqref{eq:thetaCond} is trivial.

If only inequality $\le$ holds in \eqref{eq:Pinv} or \eqref{eq:Qinv}, then   the measure  is \emph{$\theta$-subinvariant}. Clearly, a $\theta$-subinvariant   measure is $\theta'$-subinvariant for all $\theta'\le\theta$.   For $\theta\le\theta_K$,  a   measure is $\theta$-subinvariant  for $P$    if and only if   it is $\theta$-subinvariant  for $Q$, in which case \eqref{eq:thetaCond} holds with 	$\le$  \cite[Prop 4.1]{A91}; hence we will leave out `for $P$' and `for $Q$'.   Furthermore, there exists a non-zero $\theta$-subinvariant measure  for any $\theta\le\theta_K$, while there does not exist any for $\theta>\theta_K$ \cite{Kingman63}  \cite[Thm 6.3]{SENETA}.

\begin{lemma}[\cite{QSD}] \label{lem:pos}
Assume $0< \theta\le\theta_K$. Any  non-zero $\theta$-subinvariant measure $\nu$ is fully supported on $A^c$, that is,
   $\nu_i>0$ for   $i\in A^c$.
\end{lemma}

Analogous definitions and statements can be given for right (sub)invariant eigenvectors of $P$ and $Q$, and we say that a non-negative (by convention also non-zero) vector $x$ on $A^c$  is $\theta$-(sub)invariant for $P$ or for $Q$,
  if  $ P_t x\le e^{-\theta  t}x$ for all $t\ge0$, respectively, $Q x\le  -\theta x$ holds with $\theta\le\theta_K$.   Non-negative $\theta$-subinvariant   vectors do not  exist for $\theta>\theta_K$ \cite[Th 6..2]{SENETA}.   
Eigenvectors (no matter left or right) of $P$ and $Q$ are simply referred to as eigenvectors if they are not non-negative. Generally, we leave out `non-negative' when referring to `non-negative $\theta$-(sub)invariant vectors'.

  Let $D_A=\{i\in A^c| q_{ij}>0,j\in A\}$ be the set of exit states, the states one-step away from $A$. In our framework (Section \ref{sec:MC}), $D_A$ is finite, which   implies  the following \cite{QSD,JOR}: 
    
\begin{lemma}[Prop 4.12 in \cite{QSD}]\label{lem:non-exist}
    Assume $D_A$ is finite and $0<\theta\le\theta_K$. Any   $\theta$-subinvariant  measure   is finite.   In contrast, the entries of any  non-negative $\theta$-subinvariant vector $x$  are lower bounded by a positive value,  and hence $x$ has  infinite one-norm and is positive.    
 \end{lemma}

The next theorem shows that there cannot be a $\theta$-invariant measure for $P$ without the existence of a $\theta$-invariant vector for $P$ (and \emph{vice versa}), at least in the case where each state is one-step away from at most finitely many other states. This assumption  is also part of our framework (Section \ref{sec:MC}). The proof     is in Appendix \ref{app:proofs}.

Theorem \ref{thm:pairs}   does not  require certain absorption.

\begin{theorem}\label{thm:pairs}
  Let $0<\theta\le\theta_K$.  1)  Assume $D_{\to j}=\{i\in A^c| q_{ij}>0\} $ is finite for all $j\in A^c$, and that  there is a $\theta$-invariant   vector   for $P$. Then, there exists   a    $\theta$-invariant    measure    for $P$. 
  2) Assume  $D_{i\to}=\{j\in A^c| q_{ij}>0\} $ is finite for all $i\in A^c$, and that  there is   a    $\theta$-invariant    measure    for $P$. Then,  there exists   a      $\theta$-invariant   vector   for $P$.  
Furthermore, if $D_A$ is finite then the $\theta$-invariant    measure is a QSD for $P$.
     \end{theorem}

Below is a comparison result on the number of states at which one QSD is larger than another. 
  
\begin{theorem}\label{cor:2measures}
Assume $\nu$ and $\mu$ are two different QSDs for $\theta$ and $\theta'$, respectively, and $0<\theta\le \theta'\le\theta_K$. If $\theta<\theta'$, then $\#\{i\in A^c| \nu_i>\mu_i\}=\infty$. If $\theta=\theta'$, then  $\#\{i\in A^c| \nu_i>\mu_i\}= \#\{i\in A^c| \nu_i<\mu_i\}=\infty$.
\end{theorem}

 In the context of stationary measures of Markov chains, we have numerically observed     patterns of point probabilities similar to those   reported in Theorem \ref{cor:2measures} \cite{HWX}.  For BD processes, more can be said: if $\theta<\theta'$, then the complement set $\#\{i\in A^c| \nu_i< \mu_i\}$ is finite \cite{QSD}.
  However, we are not aware of an example with two QSDs for the same $\theta$. In Appendix \ref{app:extTwo}, we give an example for which there exist two $\theta(=2)$-invariant infinite measures for $P$ (and hence for $Q$), and characterize all such measures as a one-dimensional cone with two extremal rays. Additionally, we construct another example in Appendix \ref{app:twoInv}, that falls into the setting of Section \ref{sec:MC} with two $\theta$-invariant infinite measures for $Q$ such that all such $\theta$-invariant measures for $Q$ is \emph{two-dimensional}.
   
 \subsection{The trajectories that survive forever}
 \label{sec:trajectory}
 
 We  characterise the trajectories that survive forever in our framework  in  Section \ref{sec:MC}. The proofs are in Appendix \ref{app:proofs}.
  
   \begin{lemma} \label{lem:seqtn}
 Assume $D_A$ is finite and $\theta_K>0$.
Consider the ratios
 \begin{equation*} 
  F_{ji}(s,t)=\frac{\PP_j(\tau_A>t-s)}{\PP_i(\tau_A>t)},\quad s,t\ge0,\quad  i,j\in A^c,
 \end{equation*}
 and assume there are   functions $f_{ji}\colon \R_{\ge0}\to \R_{\ge0}$, $i,j\in A^c$, such that
$$F_{ji}(s,t)\to f_{ji}(s)\quad \text{for}\quad t\to\infty,\quad\text{for all}\quad i,j\in A^c,$$
Let $i_0\in A^c$ be arbitrary, define $x_{i_0}=1$ and $x_j = x_{i_0}f_{ji_0}(0) >0$ for $j\in A^c$.  Then, the following holds:
\begin{itemize}
\item $f_{ji}(s)=\frac{x_j}{x_i}e^{\theta_K s},$ for $ i,j\in A^c,$   $ s\in\R_{\ge0},$
\item The   vector $x=(x_i)_{i\in A^c}$ is   $\theta_K$-subinvariant, and $\theta_K$-invariant if and only if $r_{ij}(t)=p_{ij}(t)\frac{x_j}{x_i}e^{\theta_K t},$ $j\in A^c$, is a probability kernel for each $i\in A^c$,
 \end{itemize}
  \end{lemma}
 
  The next proposition is similar in spirit to \cite[Thm 4.3]{JR1995}. 
  
  \begin{proposition}\label{thm:firsttime}  
Assume as in Lemma \ref{lem:seqtn} and that $x$  is a  $\theta_K$-invariant vector. 
 Then,  the conditional   process of $X_u$, $0\le u\le t$, given $\tau_A>t$ converges weakly (in the sense of the Skorohod metric) as $t\to\infty$ to a Markov process, say $(Z_t)_{t\ge0}$,   with finite dimensional marginal distributions,
\begin{align}\label{eq:MClimit}
p _{i_0}(Z_{t_1}=i_1,\ldots,Z_{t_k}=i_k )&:=\lim_{t\to\infty} \PP_{i_0}(X_{t_1}=i_1,\ldots,X_{t_k}=i_k |\tau_A>t)\nonumber \\
&\white{:}=\PP_{i_0}(X_{t_1}=i_1,\ldots,X_{t_k}=i_k)e^{\theta_K t_k}\frac{x_{i_k}}{x_{i_0}},
 \end{align}
 for $t_0=0<t_1<t_2<\cdots<t_k<t$,     $i_0,\ldots,i_k\in A^c$.   

  If there exists a $\theta_K$-invariant measure $\nu$, then the  measure $\pi$ defined by $ \pi_i=x_i\nu_i$,   $i\in A^c$, is a stationary measure of the Markov chain $(Z_t)_{t\ge0}$.
\end{proposition}

In  the case of BD processes,   the limits always exist \cite{QSD}. Provided the limits \eqref{eq:MClimit} exist, $(Z_t)_{t\ge0}$ defines a Markov process, even if we do not have  weak convergence of the process $(X_u)_{0\le u\le t}$ conditioned on $\tau_A>t$.

 \subsection{Markov chain assumptions}
 \label{sec:MC}
 
We define a class of CTMCs on $\N_0$ in terms of a finite  set of jump vectors and   non-negative transition (rate) functions. Specifically, assume  $\Omega\subseteq\Z$ is a  finite set and $\cF=\{\lambda_{\om}\colon \om\in\cT\}$ is a set of non-negative transition  functions on $\N_0$, 
$$\lambda_{\om}\colon\N_0\to\R_{\ge0},\quad \om\in\cT,$$
such that $\lambda_\om(n)$ is the propensity to jump to the state $n+\om$ if currently in the state $n$.
By convention, we denote
\begin{equation}\label{eq:convention}
\lambda_\omega(n)=0\quad\text{for}\quad  n<0, \, \om\in\Omega,\quad\text{and}\quad\lambda_\omega\equiv 0\quad\text{if}\quad\omega\not\in\Omega.
\end{equation}
  A $q$-matrix might be defined from the transition  functions,
$$Q_0=(q_{ij})_{i,j\in \N_0},\quad  q_{ij}=\left\{ \begin{array}{cl} \lambda_{j-i}(i), & \quad   i\not=j\\ -\sum_{\om\in\Omega}\lambda_\om(i),& \quad i=j,\end{array}\right.$$
which gives rise to a  class of CTMCs $(X_t)_{t\ge 0}$ on $\N_0$ by assigning an initial state $X_0\in\N_0$.
For convenience, we identify the class of CTMCs with $(\Omega,\cF)$.
 
We make the following   assumptions, with $\Omega_+=\Omega\cap\N$ and $\Omega_-=\Omega\cap(-\N)$:
 
 \begin{itemize}
\item[({\bf A1})] $\Omega$ is finite, $0\not\in\Omega$, $\cT_-\neq\varnothing$ and $\cT_+\neq\varnothing$.  
\item[({\bf A2})] For $\om\in\cT$, there is $\si_\om\in\N_0$ such that $\lambda_{\om}(n)>0$ if and only if 	$n\ge\si_\om$.
 \item[({\bf A3})] $\Omega$ is  relatively prime, that is, the   greatest  common divisor of $|\om|$, $\om\in\Omega$, is one.
 \item[({\bf A4})] There exists $\om\in\Omega_-$ such that $\si_\om+\om<\sA$,
 \end{itemize}
where
 $$\sA=\min\{\si_\om\,\colon\, \om\in\Omega_+\}$$ 
  is the smallest state at which a forward jump is possible.   Under the four conditions ({\bf A1})--({\bf A4}), it follows that  $A^c=\N_0+\sA$ is an open  irreducible class with absorbing set $A=\{0,\ldots,\sA-1\}$, such that $D_A$ is finite  \cite{SD}.  Also, the sets $D_{\to j}$ and $D_{i\to}$ in Theorem  \ref{thm:pairs} are finite for all $i,j\in A^c$. However, ({\bf A1})--({\bf A4}) are not sufficient for certain absorption, so we still need to impose the conditions  in Section \ref{sub:QSD}.
 
 If ({\bf A1}) is not fulfilled, then the Markov chain is either a pure birth or pure death process, and there will not be a countably infinite irreducible class.    Condition ({\bf A2}) is a regularity condition that rules out finite non-singleton irreducible classes.  We intentionally don't `simplify' the setting to $A=\{0\}$, since we want to keep  the structure imposed by $\Omega$, potentially with multiple absorbing states. Condition ({\bf A3}) ensures the irreducibility (i.e., the existence of a unique infinite communicating class). If ({\bf A3}) is not fulfilled, one might rename the states and resize the jump sizes by dividing the positive greatest common divisor of $\Omega$ \cite{SD}. Condition ({\bf A4}) ensures the set of absorbing states is non-empty; if it were violated, then $\{a,a+1,\ldots\}\subseteq\N_0+\sA$ is a closed irreducible class with $a=\min_{\om\in\Omega_-} (\si_\om+\om)$ \cite{SD,XHW20b}.

  In particular, birth-death processes satisfy ({\bf A1}) and ({\bf A3})  with $\Omega_-=\{-1\}$, $\Omega_+=\{+1\}$, and also ({\bf A2}) provided the birth and death rates for the non-zero states   are positive. If so, then $\si_1=1$ and $\si_{-1}=1$. Also  skip-free processes to the left with $\Omega_-=\{-1\}$, and skip-free processes to the right with $\Omega_+=\{+1\}$ satisfy  ({\bf A3}).

 \subsection{One-species SRNs}

 We   introduce one-species SRNs as these form a primary source of examples. For SRNs in general, see \cite{AK15}.  A one-species SRN is a finite  labelled digraph   $(\cC,\cR)$ with an associated class of CTMCs on $\N_0$.   
 The elements of $\cR$ are   \emph{reactions}, denoted by $y\stackrel{\eta}{\longrightarrow} y'$, where $y,y'\in\cC$ are   \emph{complexes} and the label is a non-negative  \emph{intensity  function} $\eta\colon\N_0\to[0,\infty)$ on $\N_0$. Each complex is   an integer multiple   of the species $\tS$, that is, $n\tS$ for some $n\in\N_0$.   
 
The complexes are represented as elements of $\N_0$ via the natural embedding.  The associated CTMCs $(X_t)_{ t\geq 0}$ are indexed by their initial value $X_0$ and  given by
\begin{align*}
 X_t=X_0+\sum_{y\to y'\in \cR}(y' -y ) Y_{y\to y'}\left(\int_0^t \eta_{y\to y'}(X_s)\,ds\right),
\end{align*}
where $y\to y'$   and $Y_{y\to y'}$, $y\to y'\in\cR$, are independent  unit-rate Poisson processes  counting the number of occurrences of    reaction $y\to y'$ \cite{AK15}. We assume the intensity function  $\eta_{y\to y'}$  satisfies the following  compatibility condition: 
\begin{align}\label{eq:comp}
  \eta_{y\to y'}(n) > 0 \quad \Leftrightarrow \quad n\geq  y.
\end{align}
  Thus, every reaction can only `fire' when the copy-number of the  species in the current state is no 
 smaller than that of the  source complex.  If so, then the chain jumps from state $n$ to state $n+(y'-y)\in\N_0$ (as $n\ge y$).

One-species SRNs fit  with  the setting of Section \ref{sec:MC}, by letting
$$\Omega =\{y'-y\,\colon\, y\stackrel{\eta}{\longrightarrow} y'\in\cR\}$$
 and  $\cR_\om  =\{y\stackrel{\eta}{\longrightarrow} y'\in\cR\,\colon\, \om=y'-y\}$, $\om\in\Omega$. Then, $\cR=\cup_{\om\in\Omega}\cR_\om $ and
   \begin{align*}
\si_\om &=\min\{y \,\colon\, y\stackrel{\eta}{\longrightarrow} y'\in\cR_\om\},\\
\lambda_\om(n)&=\sum_{ y\to y'\in\cR_\om  } \eta_{y\to y'}(n),\quad n\in\N_0,\quad\om\in\Omega.
   \end{align*}
   By assumption $\Omega$ is finite. The remaining part  of  ({\bf A1}) and   ({\bf A2})--({\bf A4})  depend on the specific reactions and the transition functions.
 Criteria for certain absorption in one-species SRN Markov chains with polynomial transition functions are given in \cite{SD}.

 \section{$\theta$-invariant measures and vectors for $Q$}

The   objective of this section is to   give a  recursive characterisation of $\theta$-invariant   measures (left eigenvectors) and $\theta$-invariant  vectors (right eigenvectors) for the $q$-matrix. Throughout the section, we assume $(\Omega,\cF)$ is given and that   ({\bf A1})--({\bf A4}) are fulfilled. To emphasise, we  do \emph{not}  need the assumptions of  Section \ref{sub:QSD} in this section.

 For convenience and easy reference, Table \ref{tab:tab1} introduces   parameters that will be   used frequently. Furthermore,  the point masses of a measure $\nu$   are given as $\nu(n)$, rather than as $\nu_n$, and similarly for the elements of a vector, we write $x(n)$ rather than $x_n$.

\begin{table}
\begin{center}
\begin{tabular}{l|l|l} 
$\om_-=\min \Omega_-$ &   $\sB= \max\{\sA,\si_{\om_-}+\om_-\}$ &  $\sD=  - \om_--1 $ \\
$\om_+=\max\Omega_+$ &  $\sG =  \si_{\om_+}$ &$\sE=\om_+ -1$  \\
$\om_*=\om_+-\om_--1$ &  $\sA=\min\{\si_\om\,\colon\, \om\in\Omega_+\}$ 
\end{tabular}
 \end{center}

\caption{Parameters used in the paper.   Trivially, $0 \le \sD < \om_*$ and $0 \le \sE < \om_*$. Furthermore, $\sA\le\sB$ and $\sA\le \sG$. The parameters $\sB,\sD$ play a role in the treatment of left eigenvectors of $Q$, while $\sG,\sE$ play a role in the treatment of  right eigenvectors of $Q$.}\label{tab:tab1}
\end{table}

 \subsection{$\theta$-invariant measures  for $Q$}
 
We start by recapitulating the definition of $\theta$-invariance for $Q$ in terms of the master equation \cite{QSD}:  A non-zero  measure $\nu$  
is $\theta$-invariant for $Q$      if and only if there exists $\theta\le\theta_K$, such that $\nu$  solves
\begin{equation}\label{eq:master}
\sum_{\omega\in\cT}\lambda_{\omega}(n-\omega)\nu(n-\omega)-\sum_{\omega\in\cT}\lambda_{\omega}(n)\nu(n) = -\theta  \nu(n),\quad n\ge \sA,
 \end{equation}
 where by convention  $\nu(n)=0$ for $n<\sA$. All sums are finite by   ({\bf A1}).

 We will use the next two lemmas to prove  Theorem~\ref{th-1} below.   Similar  conclusions (with similar proofs) hold for $\theta$-subinvariant measures.
 
\begin{lemma}\label{lem:nonzero}
 Let $\nu$ be a    $\theta$-invariant  measure  for $Q$, 
 solving \eqref{eq:master}.   Then,    $\theta <\sum_{\om\in\Omega}\lambda_\om(n)$ and $\nu(n)>0$ for all $n\ge \sA$. 
\end{lemma}

\begin{proof} 
We derive a new proof for the second claim, rather than citing Lemma \ref{lem:pos} to avoid reference to the assumptions of Section \ref{sub:QSD}. Assume $\nu(n)=0$  for some $n\ge\alpha$. Then, using \eqref{eq:master},  for all states  $m$ one step away from $n$, we have $\nu(m)=0$. Recursively, using irreducibility ({\bf A3}) as well as ({\bf A1}), for all states $m$, we have  $\nu(m)=0$, which contradicts with that $\nu$ is a $\theta$-invariant measure for $Q$. 
 From $\nu(n)>0$ and \eqref{eq:master}, we have $\theta \le \sum_{\om\in\Omega}\lambda_\om(n)$ for $n\ge \sA$. If equality holds for some $n\ge \sA$, then  $0 = \sum_{\om\in\Omega}\lambda_\om(n-\om)\nu(n-\om)$, which contradicts irreducibility.
\end{proof}

 The  parameters $\sD$ and $\om_*$ in Lemma \ref{pro-2} are defined in Table \ref{tab:tab1}. 

 \begin{lemma}\label{pro-2} 
 A   non-zero measure $\nu$    
 is  $\theta$-invariant  for $Q$     if and only if   
\begin{align} \label{eq:master2}
-\theta\,\nu(n-\sD) &=     \sum_{k=-1}^{\om_*} g_k(n)\nu(n-k), \quad n\ge {\sA+\sD},
\end{align}
 where
\begin{align}\label{eq:gnk}
g_k(n)&=\left\{\begin{array}{cl}  \lambda_{k-\sD}(n-k), &\quad  \text{for}\quad   k\not=\sD,\\
- \sum_{\omega\in\cT}\lambda_{\omega}(n-\sD), &\quad  \text{for}\quad k=\sD,\end{array}\right.
\end{align}
for $k=-1,0,\ldots,\om_*$, and $\theta\le\theta_K$. Generally, a vector $\nu$ is a  left eigenvector  of $Q$ if and only if  it takes the form \eqref{eq:master2} for some $\theta\in\R$.
\end{lemma}
 
 \begin{proof}
Equation \eqref{eq:master2} is  the defining equation of $\theta$-invariance for $Q$ evaluated at the state  $n-\sD$, see \eqref{eq:master}. The jump sizes range from $\om_-$ to $\om_+$, hence the summation is from $k=-1$ to $\om_*=\om_+-\om_--1$.   
If $k-\sD\not\in\Omega$, then $\lambda_{k-\sD}\equiv0$ by convention.  
\end{proof}

The lemma gives $\nu(n+1)$ in terms of $\nu(n), \nu(n-1),\ldots,\nu(n-\om_*)$, provided the coefficient $g_{-1}(n)=\lambda_{\om_-}(n+1)$ is not zero. This is the case if $n+1\ge \si_{\om_-}$, which implies  $g_{-1}(n)>0$ at least for $n\ge {\sB+\sD}$, where $\sB$ is defined in Table \ref{tab:tab1}.   Thus, the lemma characterises $\nu$ recursively from the values it takes on $\sA,\ldots,\sB+\sD$.

We will show that for a left eigenvector, $\nu$, the point masses $\nu(n)$ can be given as a linear combination of $\sD+1$ terms selected from  $\nu(\sA),\ldots,\nu({\sB+\sD})$. The \emph{indices} of these terms are the same   for all $n$ and all $\theta\in\R$.     To ease the presentation, we start out with two examples.  

\begin{example} \label{ex:equations1} 
Consider the SRN with  reactions 
$$\tS\ce{->[\lambda_{1}]}2\tS\ce{->[\lambda_{-2}]}0,\quad 3\tS\ce{<=>[\lambda_{3}][\lambda_{-3}]}6\tS,$$
assuming the intensity functions fulfil the compatibility condition \eqref{eq:comp}. Each jump vector corresponds to a unique reaction, hence $\lambda_i=\eta_i$. We have  $\om_-=-3$, $\om_+=3$, hence, $\om_*=5$. Furthermore, $\sA=1,$     $\sB=3$, and $\sD=2$.  
 
Lemma \ref{pro-2} yields for $n\ge\sA+\sD=3$, that is, for $n+1= 4,5,6,7,\ldots$ (in that order) with $g_{-1}(n)\nu(n+1)$ on the left hand side of the equations:
\begin{align}\label{eq:reduced}
0&=(\lambda_{1}(1)-\theta) \nu(1) -\lambda_{-2}(3)\nu(3)\nonumber \\
  0&=-\lambda_{1}(1)\nu(1) +(\lambda_{-2}(2)+\lambda_{1}(2)-\theta)\nu(2) -\lambda_{-2}(4)\nu(4) \nonumber\\
\lambda_{-3}(6)\nu(6)&=-\lambda_{1}(2)\nu(2)+(\lambda_{1}(3)+\lambda_{3}(3) + \lambda_{-2}(3)-\theta)\nu(3)
   -\lambda_{-2}(5) \nu(5)\\
\lambda_{-3}(7)\nu(7)&=\ldots \nonumber
\end{align} 
where zero terms are left out.
The first two equations give $\nu(3)$ and $\nu(4)$ as functions of $\nu(1)$ and $\nu(2)$ for all $\theta\in\R$, but not vice versa unless $\theta\not=\lambda_1(1)$ and $\theta\not=\lambda_{-2}(2)+\lambda_2(1)$.   
The third equation gives $\nu(6)$ in terms of $\nu(1), \nu(2), \nu(5)$.  Hence, any $\nu(n)$, $n\ge \sA$, is determined from $\sD+1=3$ terms, namely $\nu(1), \nu(2), \nu(5)$, irrespectively what value $\theta$ takes.    Note that there are $\sB-\sA=2$ equations that equate to zero.  Additionally, any $\theta\in\R$ and $(\nu(1), \nu(2), \nu(5))\in\R^3$ determine  a left eigenvector of $Q$, and \emph{vice versa}, any left eigenvector is determined by a $\theta\in\R$ and a vector $(\nu(1), \nu(2), \nu(5))\in\R^3$.
\end{example}

\begin{example}\label{ex:AB}
 Consider   the SRN  with reactions
 $$\tS\ce{->[\lambda_{1}]}2\tS\ce{->[\lambda_{-2}]}0,$$
assuming the   compatibility condition  \eqref{eq:comp}. We have $\om_-=-2$, $\om_+=1$,  $\om_*=2$, and $\sA=\sB=1$, and $\sD=1$, using  $\sB=\max\{\sA,\si_{\om_-}+\om_-\}.$  In this case,  $\si_{\om_-} =2$ such that $g_{-1}(n)=\lambda_{-2}(n+1)>0$ for all $n\ge1$.  Lemma \ref{pro-2} yields for $n\ge\sA+\sD=2$, that is, for $n+1= 3,4,5,6,\ldots$ (in that order)  with $g_{-1}(n)\nu(n+1)$ on the left hand side of the equations:
\begin{align*}
 \lambda_{-2}(3)\nu(3)&=(\lambda_{1}(1)-\theta) \nu(1) \nonumber \\
\lambda_{-2}(4)\nu(4)&=(\lambda_{-2}(2)+\lambda_{1}(2)-\theta)\nu(2)  -\lambda_{1}(1)\nu(1)\nonumber\\
\lambda_{-2}(5)\nu(5)&=(\lambda_{-2}(3)+\lambda_{1}(3)  -\theta)\nu(3) -\lambda_{1}(2) \nu(2)\\
\lambda_{-2}(6)\nu(6)&=\ldots
\end{align*} 
  Consequently, $\nu(n)$, $n\ge \sA$, can be solved recursively in terms of the first $\sD+1=2$ terms, $\nu(1),\nu(2)$ for all $\theta\in\R$.    As $\sB-\sA=0$, then there are no equations that equate to zero.
   \end{example}

Let  $G(\theta)$, $\theta\in\R$, be the   
matrix  with entries
\begin{align}\label{eq:H}
G_{mn}(\theta) &=\left\{ \begin{array}{cl} -\lambda_{(m-n)}(n),& \quad m\not=n,\\
\sum_{\omega\in \Omega}\lambda_{\omega}(m)-\theta, & \quad m=n,
\end{array}\right.
\end{align}
for $n=\sA,\ldots,{\sB+\sD}$, and $m=\sA,\ldots,\sB-1$. In \eqref{eq:H}, the convention  \eqref{eq:convention} is used and rows and columns are indexed from $\sA$ for convenience. If    $\sB=\sA$, then $G(\theta)$ is the empty matrix. In Example \ref{ex:equations1}, the two first equations in \eqref{eq:reduced}  correspond to the equation
$$0= G(\theta) \,(  \nu(\sA),\ldots,  \nu(\sB+\sD))^\intercal.$$
In Example \ref{ex:AB}, $G(\theta)$ is empty. We seek a general procedure to select $\sD+1$ independent variables and $\sB-\sA$ dependent variables, given as linear combinations of the independent variables.

 \begin{lemma} \label{lem:Hmatrix}
  The rank of $G(\theta)$, $\theta\in\R$, is $\sB-\sA$.   For every $m=\sA,\ldots,\sB-1$, let $G_{m i_m}(\theta)$ be the last non-zero entry in the $m$-th row of $G(\theta)$, and let $G_{i_m}(\theta)$ be the $i_m$-th column of $G(\theta)$. 
Then,  it follows that
\begin{itemize}
\item[-] $i_m$, $m=\sA,\ldots,\sB-1$, are independent of $\theta\in\R$,
\item[-] $m<i_m<i_{m+1}$ for $m=\sA,\ldots,\sB-1$ with $i_{\sB}=\sB+\sD$,
\item[-]   $G_{i i_m}(\theta)=0$ for $i=\sA,\ldots,m-1$ and $m=\sA,\ldots,\sB$,
 \item[-] The column vectors $ G_{i_\sA}(\theta),\ldots,G_{i_{\sB-1}}(\theta) $   are    linearly independent.
  \end{itemize}
  \end{lemma}
 
 \begin{proof}
 Assume $\sA<\sB$, otherwise the lemma reduces to triviality.
By ({\bf A2}) and ({\bf A4}), for all $m=\sA,\ldots,\sB-1$,   there is $\om\in\Omega_-$, such that $\lambda_\om(m-\om)>0$ and $m<m-\om\le\sB-1-\om_-=\sB+\sD=\si_{\om_-}-1$. The latter equality implies $\om>\om_-$ and hence $G_{\sB+\sD}(\theta)=0$. It follows that $m<i_m$, and  further $i_m<i_{m+1}$ by  ({\bf A2}). If $G_{i i_m}(\theta)\not=0$ for some $i<i_m$, then by  ({\bf A2}) $i_m$ is not the largest index of a non-zero entry of the $m$th row of $G(\theta)$.  
 \end{proof}
Let 
$$I=\{i_\sA,\ldots,i_{\sB-1}\},\quad J=\{\sA,\ldots,{\sB+\sD}\}\setminus I.$$
In total, there are $\sB-\sA$ elements in $I$, and $\sD+1$ elements in $J$.  If $\sA=\sB$, then $J=\{\sA,\ldots,\sA+\sD\}$ and $I=\emptyset$, and if $\sA<\sB$, then $\sA,\sB+\sD\in J$. Define the matrix  $G_{I,J}(\theta)$ by
\begin{align*}
G_{I,J}(\theta)&= (\,G_I(\theta)  \,\, G_J(\theta)\,), \quad\theta\in\R,
 \end{align*}
 where $G_I(\theta)$, resp.  $G_J(\theta)$, denotes the matrix with columns of $G(\theta)$ with indices  (arranged in the increasing order)   in $I$, resp. $J$. By Lemma \ref{lem:Hmatrix}, the matrix $G_I(\theta)$   is square, lower diagonal and invertible. Consequently,
\begin{align}\label{eq:HIJ}
   0= G(\theta) \nu(I\cup J )
\quad \Leftrightarrow \quad   \nu(I)=-G_I^{-1}(\theta) G_J(\theta)\nu(J), \quad\theta\in\R,
\end{align}
 where $\nu(M)$  is the column vector with entries $\nu(i)$, $i\in M$, assuming $M$ is ordered numerically.
  In Example \ref{ex:equations1},  $I=\{3,4\}$, $J=\{1,2,5\}$, and 
  $$G_I=\begin{pmatrix} \lambda_{-2}(3) & 0\\ 0 &\lambda_{-2}(4)\end{pmatrix}, \quad G_J=\begin{pmatrix} \lambda_{1}(1)-\theta & 0&0\\ -\lambda_{1}(1)\nu(1) &\lambda_{-2}(2)+\lambda_{1}(2)-\theta&0\end{pmatrix}.$$

 Define the functions  
     $$R_j\colon \Z\times\R\to\R,\quad j\in J,\vspace{-.3cm}$$
 \begin{align}\label{eq:gamma2}
\begin{aligned}
R_j(n,\theta)&=0, & \text{for}\quad  n&< \sA, \\
R_j(n,\theta)&= K_{nj}(\theta),& \text{for}\quad  n&\in I,  \\
 R_j(n,\theta)&=\delta_{nj},&\text{for}\quad  n&\in J, 
\end{aligned}
\end{align} 
where $K(\theta)=-G_I^{-1}(\theta) G_J(\theta)$, and
\begin{align}\label{eq:gamma}
R_j(n+1,\theta)&=\frac{-1}{g_{-1}(n)}\left(\sum_{k=0}^{\om_*}g_k(n) \,R_j(n-k,\theta)+\theta\, R_j(n-\sD,\theta)\right),   
 \end{align} 
 for $n \ge {\sB+\sD}$, noting that $g_{-1}(n)= \lambda_{\om_-}(n+1)>0$ for $n \ge {\sB+\sD}$. Equation \eqref{eq:gamma} is equivalent to \eqref{eq:master2} by rearrangement, with $\nu$ replaced by $R_j$.

 \begin{corollary} 
 $R_j(n,\theta)$, $n\ge \sA$, $j\in J$, are polynomials in $\theta\in \R$.    \end{corollary}

\begin{proof}
The matrix $G_J(\theta)$ has entries that are constant or linear in $\theta$. The diagonal elements of $G_I(\theta)$ do not depend on $\theta$, while the off-diagonal (lower triangular) elements depend  linearly (or are constant) on $\theta$. Hence, the determinant of $G_I(\theta)$ does not depend on $\theta$, yielding that the entries of $G_I(\theta)^{-1}$ depend  polynomially on $\theta$.  
\end{proof}

  \begin{theorem}\label{th-1}
A   non-zero measure $\nu$ 
is $\theta$-invariant for $Q$  if and only if   
\begin{align}
\nu(n)&=\sum_{j\in J} \nu(j)R_j(n,\theta ), \quad\text{for}\quad n\ge \sA.\label{Eq-3} 
\end{align}
Moreover, a vector is a left eigenvector for $Q$ if and only if  it takes the form  \eqref{Eq-3} for some   $\nu(J) \in\R^{\sD+1}$ and   $\theta\in\R$. 
 \end{theorem}

 We refer to $ \nu(J) \in\R^{\sD+1}$ as a \emph{generator} and $\nu(j)$, $j\in J$,   as the \emph{generating terms}.  

\begin{proof} 
Assume $\nu$ is  $\theta$-invariant for $Q$.
 The proof is by induction. Assume \eqref{Eq-3} holds for some $n\ge \sB+\sD$ and all $n'$ such that $\sA\le n'\le n$. Then, from Lemma \ref{pro-2},  
 \begin{align*}
\nu(n+1)&=\frac{-1}{g_{-1}(n)}\left(\sum_{k=0}^{\om_*}g_k(n)\nu(n-k)+\theta\nu(n-\sD) \right)\\
&=\frac{-1}{g_{-1}(n)}\sum_{j\in J}\nu(j)\left(\sum_{k=0}^{\om_*} g_k(n)R_j(n-k,\theta)+\theta\, R_j(n- \sD,\theta)\right) \nonumber \\
&=\sum_{j\in J} \nu(j)R_j(n+1,\theta),\nonumber
\end{align*}
and it holds for $n+1$.
We next turn to the induction basis.  Using \eqref{eq:HIJ} and \eqref{eq:gamma2}, it follows that   \eqref{Eq-3} holds  for  $n\in I\cup J$.

 For the reverse statement we use induction to verify the condition  in Lemma \ref{pro-2}. Assume the condition holds for $n\ge \sB+\sD$ and all $n'$ such that $\sA\le n'\le n$, then 
 \begin{align*}
\nu(n+1)&=\sum_{j\in J}\nu(j)R_j(n+1,\theta)\\
&=-\sum_{j\in J}\frac{\nu(j)}{g_{-1}(n)}\Big(\sum_{k=0}^{\om_*}g_k(n)R_j(n-k,\theta)+\theta R_j(n-\sD,\theta)\Big) \\
&=-\frac{1}{g_{-1}(n)}\Big(\sum_{k=0}^{\om_*} g_k(n)\nu(n-k )+\theta\nu(n-\sD)\Big),
\end{align*}
and \eqref{Eq-3} holds for $n+1$.  For the induction basis, we   verify Lemma \ref{pro-2} for ${\sA+\sD}\le n< {\sB+\sD}$, which is equivalent to   \eqref{eq:master} for $\sA\le n\le \sB-1$, which is equivalent  to
\eqref{eq:HIJ}. Done.
 
 The last statement is straightforward as the above arguments do not make use of $\nu$ being non-negative.
 \end{proof}

  \begin{corollary}
If there exists   a    $\theta$-invariant measure $\nu$  for   $Q$ with $\theta\le\theta_K$, then  for all  $n\in\N_0+\sA$, there exists   $j=j(n)\in J$  such that $R_j(n,\theta) >0$.
\end{corollary}

\begin{proof}
If   $R_j(n,\theta) \le 0$ for all $j \in J$ and some   $n\in\N_0+\sA$, then $\nu(n)\le 0$ according to \eqref{th-1}, contradicting Lemma \ref{lem:nonzero}.
\end{proof}

Let $R_j(\cdot,\theta)$, $\theta\in\R$, $j\in J$, denote the sequence $R_j(\sA,\theta),  R_j(\sA+1,\theta),\ldots$

\begin{corollary}\label{cor:posneg}
Let $\theta\in\R$.  If $\omega_-<-1$, that is, if   $\sD\not=0$, then the  sequence  $ R_j (\cdot,\theta)$  has both positive and negative terms for all $j\in J$.    
\end{corollary}

\begin{proof}
  Recall that $R_j(n,\theta)=\delta_{nj}$ for $n,j\in J$ and let $v_k=(v_k(j))_{j\in J}$, $\nu_k(j)=\delta_{kj}$, $k,j\in J$,  be   generators. Then, trivially $R_k(n,\theta)=\nu_k(n)$ for $n,k\in J$ and \eqref{Eq-3} becomes
\begin{align*}
\nu_k(n)&=\sum_{j\in J}\nu_k (j)R_j(n,\theta) =R_k(n,\theta). 
\end{align*}
 Since $\nu_k(k)=1$ and $\nu_k(n)=0$, $k\not= n\in J$, then by Lemma \ref{lem:nonzero}, there must be a negative term, hence the conclusion follows.  Note that if $\nu_k(n)\ge 0$ for all $n\ge\sA$, then $\nu_k$ is a   measure and Lemma \ref{lem:nonzero} applies.
 \end{proof}

  \begin{corollary}\label{cor:closed}
 For a fixed $\theta\le\theta_K$,    the  space of  $\theta$-invariant measures for   $Q$ (resp.~QSDs) whose generators have one-norm equal to one,  forms a   closed convex cone of  dimension at most $\sD+1$, potentially empty.  Furthermore, for fixed $\theta\in\R$, the linear space of left eigenvectors of $Q$ is $(\sD+1)$-dimensional with basis $(\nu_j)_{j\in J}$, where $\nu_j(n)=\delta_{nj}$ for $n\in J$.
\end{corollary}

\begin{proof}
The only statement with a non-trivial proof is that the convex cone is closed.
Let $\nu_k(J)$, $k\ge1$, be a sequence of converging generators with limit $\nu(J)$. Then, $\nu(n)\ge0$ for all $n\ge\sA$. If $\nu(n)=0$ for some $n\ge\sA$, then by Lemma \ref{lem:nonzero}, there is $m\ge\sA$, such that $\nu(m)<0$, contradicting $\nu(m)\ge0$. Hence, $\nu(n)>0$ for all $n\ge\sA$, and $\nu$ is a $\theta$-invariant measure for   $Q$ (resp.~QSD).
\end{proof}

Corollary \ref{cor:closed} shows    that there cannot be a $\theta$-invariant measure for $Q$ for all probability vectors $\nu(J)\in\R^{\sD+1}_{>0}$.
The case $\om_-=-1$ is discussed in Section \ref{sec:skipleft}.   A few   properties of $R_j(n,\theta)$  are given in Appendix \ref{app:RS}.

 \subsection{$\theta$-invariant   vectors for $Q$} 

A    non-negative  vector $x$ with indices in $\N_0+\sA$  is $\theta$-invariant for $Q$ if and only if there exists $\theta\le\theta_K$, such that $x$  solves
 \begin{equation}\label{eq:masterVec}
 \sum_{\omega\in\cT}\lambda_{\omega}(n) x(n+\omega)-\sum_{\omega\in\cT}\lambda_{\omega}(n)x(n)=-\theta  x(n),\quad n\ge \sA,
 \end{equation}
 where by convention  $x(n)=0$ for $n <\sA $. All sums are finite by   ({\bf A1}).    
 
The exposition for   $\theta$-invariant  vectors is very similar to that of non-zero $\theta$-invariant    measures, and we proceed without many details of proofs.

\begin{lemma} 
 Let $x$ be a   $\theta$-invariant  vector  for $Q$, 
 solving \eqref{eq:masterVec}.  
 Then,     $\theta < \sum_{\om\in\Omega}\lambda_\om(n)$ and $x(n)>0$ for all $n\ge \sA$.
\end{lemma}

 Recall that the parameters 
$\sE$ and $\om_*$ in Lemma \ref{pro-2-vector} are defined in Table \ref{tab:tab1}.
 
 \begin{lemma}\label{pro-2-vector} 
A   non-negative vector $x$ 
 is $\theta$-invariant for $Q$ 
   if and only if   
\begin{align} \label{eq:master2vector}
-\theta\,x(n-\sE) &=     \sum_{k=-1}^{\om_*} h_k(n)x(n-k), \quad n\ge \sA+\sE,
\end{align}
 where
\begin{align}\label{eq:hkn}
h_k(n)&=\left\{\begin{array}{cl}  \lambda_{ \sE-k}(n-\sE), &\quad  \text{for}\quad   k\not=\sE,\\
- \sum_{\omega\in\cT}\lambda_{\omega}(n-\sE), &\quad  \text{for}\quad k=\sE,\end{array}\right.
\end{align}
for $k=-1,0,\ldots,\om_*$ and  $\theta\le\theta_K$. Generally, a vector $x$ is a  right eigenvector  of $Q$ if and only if it takes the form \eqref{eq:master2vector} for some $\theta\in\R$.
\end{lemma}

 The structure of \eqref{eq:master2vector} is the same as that of \eqref{eq:master2},  with $\delta=-\om_--1$ replaced by $\sE=\om_+-1$, and $g_k(n)$ by $h_k(n)$.  
The lemma gives $x(n+1)$ in terms of $x(n), x(n-1),\ldots,x(n-\om_*)$, provided the coefficient $h_{-1}(n)=\lambda_{\om_+}(n-\sE)$ is not zero. This is the case if $n-\sE\ge \si_{\om_+}$.

Let  $H(\theta)$, $\theta\in\R$, be the   matrix  with entries
\begin{align}\label{eq:L}
H_{mn}(\theta) &=\left\{ \begin{array}{cl}-\lambda_{(n-m)}(m),& \quad m\not=n,  \\
\sum_{\omega\in \Omega}\lambda_{\omega}(m)-\theta, & \quad m=n,
\end{array}\right.
\end{align}
for $n=\sA,\ldots,\sG+\sE$, and $m=\sA,\ldots,\sG-1$, see Table \ref{tab:tab1} for a definition of $\sG$. In \eqref{eq:L}, the convention  \eqref{eq:convention} is used and rows and columns are indexed from $\sA$ for convenience. If    $\sG=\sA$, then $H(\theta)$ is the empty matrix.   

 \begin{lemma} \label{lem:Lmatrix}
  The rank of $H(\theta)$, $\theta\in\R$, is $\sG-\sA$.  For every $m=\sA,\ldots,\sB-1$, let $H_{m i_m}$ be the last non-zero entry in the $m$-th row of $H$, and let $H_{i_m}$ be the $i_m$-th column of $H$.  Then,  
   
   \begin{itemize}
\item $i_m$, $m=\sA,\ldots,\sG-1$, are independent of $\theta\in\R$,
\item $m<i_m<i_{m+1}$ for $m=\sA,\ldots,\sG-2$ and $\sG-1<i_{\sG-1}$,
\item   $H_{i i_m}(\theta)=0$ for $i=\sA,\ldots,m-1$ and $m=\sA,\ldots,\sG-1$,
 \item The column vectors $H_{i_\sA}(\theta),\ldots,H_{i_{\sG-1}}(\theta) $   are    linearly independent.   \end{itemize}
  \end{lemma}
 
 \begin{proof}
 Assume $\sA<\sG$, otherwise the lemma reduces to triviality. By definition of $\sA$, there is $\om\in\Omega_+$, such that $\lambda_\om(m)>0$ for all $m=\sA,\ldots,\sG-1$. Furthermore,  $m<m+\om\le\sG-1+\om_+=\sG+\sE=\si_{\om_+}+\om_+-1$.  Hence, $i_m$ is well defined and $\om<\om_+$. Consequently, $H_{i,\sG+\sE}=0$ for $i=\sA,\ldots,\sG-2$, while $H_{\sG-1,\sG+\sE}$ might be non-zero (contrary to Lemma \ref{lem:Hmatrix}). It follows  by induction that $H_{i i_m}(\theta)=0$ for $i=\sA,\ldots,m-1$ and $m=\sA,\ldots,\sG-2$, as otherwise ({\bf A2}) is violated.
 \end{proof}
   
Let  
$$I'=\{i_\sA,\ldots,i_{\sG-1}\},\quad J'=\{\sA,\ldots,\sG+\sE\}\setminus I'.$$
In total, there are $\sG-\sA$ elements in $I'$, and $\sE+1$ elements in 
 $J'$.  If $\sA=\sG$, then $J'=\{\sA,\ldots,\sA+\sE\}$ and $I'=\emptyset$, and if $\sA<\sG$, then $\sA \in J'$ (whereas $\sA+\sG$ does not necessarily belong to $J'$, contrary to the case of left invariant measures). Define the matrix  $H_{I',J'}(\theta)$ by
 \begin{align*} 
H_{I',J'}(\theta)&= (\,H_{I'}(\theta)  \,\, H_{J'}(\theta)\,), \quad\theta\in\R,
 \end{align*}
 where $H_{I'}(\theta)$, resp. $H_{J'}(\theta)$, denotes the matrix with columns of $H(\theta)$ with indices in $I'$, resp. $J'$. By Lemma \ref{lem:Lmatrix}, the matrix $H_{I'}(\theta)$   is square, lower diagonal and invertible. Consequently,
\begin{align*} 
   0= H(\theta) x(I'\cup J' )
\quad \Leftrightarrow \quad   x(I')=-H_{I'}^{-1}(\theta) H_{J'}(\theta)x(J'), \quad\theta\in\R,
\end{align*}
 where $x(M)$  is the column vector with entries $x(i)$, $i\in M$, assuming $M$ is ordered numerically.

 Define the functions  
    $$S_j\colon \Z\times\R \to\R,\quad j\in J',\vspace{-.3cm}$$
\begin{align*}
\begin{aligned}
S_j(n,\theta)&=0, & \text{for}\quad  n&< \sA,\\
 S_j(n,\theta)&= L_{nj},& \text{for}\quad  n&\in I',\\
 S_j(n,\theta)&=\delta_{nj},&\text{for}\quad  n&\in J',
\end{aligned}
\end{align*}
 where $L(\theta)=-H_I^{-1}(\theta) H_J(\theta)$, and
\begin{align}  \label{eq:gammavector}
S_j(n+1,\theta)&=\frac{-1}{h_{-1}(n)}\left(\sum_{k=0}^{\om_*}h_k(n) \,S_j(n-k,\theta)+\theta\, S_j(n-\sE,\theta)\right),   
 \end{align} 
 for $n \ge {\sG+\sE}$, noting that $h_{-1}(n)= \lambda_{\om_+}(n-\sE)>0$ for $n \ge \si_{\om_+}+\sE= {\sG+\sE}$.

 \begin{corollary} 
 $S_j(n,\theta)$, $n\in\N$, $j\in J'$, are polynomials in $\theta\in \R$.   
  \end{corollary}

 \begin{theorem}\label{th-1x}
A   non-negative vector $x$ 
is $\theta$-invariant for $Q$  if and only if   
\begin{align}
x(n)&=\sum_{j\in J'} x(j)S_j(n,\theta ), \quad\text{for}\quad n\ge \sA.\label{Eq-3x} 
\end{align}
Moreover, a  vector is a right eigenvector for $Q$ if and only if it takes the form \eqref{Eq-3x} for some  $x(J') \in\R^{\sE+1}$ and    $\theta\in\R$. 
 \end{theorem}

 We use the same terminology as in the previous section and refer to $x(J')\in\R^{\sE+1}$ as a \emph{generator} and $x(j)$, $j\in J'$,   as the \emph{generating terms}.    

  \begin{corollary} 
 For a fixed $\theta\le\theta_K$,    the space of     $\theta$-invariant vectors for   $Q$  whose generators have one-norm equal to one, forms a   closed convex cone of  dimension at most $\sE+1$, potentially empty.  Furthermore, for fixed $\theta\in\R$, the linear space of right eigenvectors of $Q$ is $(\sE+1)$-dimensional with basis $(x_j)_{j\in J'}$, where $x_j(n)=\delta_{nj}$ for $n\in J'$. 
 \end{corollary}
 
Unless $\sD=\sE$, then the dimensions of the left and right eigenspaces of $Q$ differ.
  
  \begin{corollary} 
If there exists a    $\theta$-invariant  vector   $\nu$  for   $Q$ with $\theta\le\theta_K$, then  for all  $n\in\N_0+\sA$ there exists   $j=j(n)\in J'$ such that $S_j(n,\theta) >0$.
\end{corollary}

Let $S_j(\cdot,\theta)$, $\theta\in\R$, $j\in J'$, denote the sequence $S_j(\sA,\theta),  S_j(\sA+1,\theta),\ldots$

\begin{corollary} 
Let $\theta\in\R$.  If $\omega_+>1$, that is, if   $\sE\not=0$, then the  sequence  $ S_j (\cdot,\theta)$  has  both  positive and negative terms for all $j\in J'$.   
\end{corollary}

The case $\om_+=1$  (skip-free Markov chains to the right)  is discussed in Section \ref{sec:skipright}.  A few   properties of $S_j(n,\theta)$  are given in Appendix \ref{app:RS}. 

We mention  that if  $\om_-=-1$  ($\sD=0$) and $\sB=\sA$, then the sequence $R_\sA(\cdot,\theta)$ is $(\sE+1)$-vector orthogonal, and if $\om_+=1$  ($\sE=0$) and $\sG=\sA$, then the sequence $S_\sA(\cdot,\theta)$ is $(\sD+1)$-vector orthogonal \cite{ISEGHEM,Maroni}. If $\om_-=-1$ and $\om_+=1$, then we retrieve the well-known orthogonality result by Karlin and McGregor for BD processes \cite{karlin}.

\subsection{$\theta$-regular measures for $Q$ and uniqueness }

A number of criteria (cf.~the references in the introduction) exist to conclude   the unique existence of  a QSD,  that is, there exists a unique extremal QSD (for $\theta_K$) and there is not a QSD for any other $0<\theta<\theta_K$.  In the case of a BD process, a complete characterisation is available: either there exists a unique extremal QSD or there is precisely one QSD for each value of $0<\theta\le\theta_K$ \cite{QSD}.
Here, we address a slightly different question of when there is \emph{at most one} QSD for a given value of $\theta$.

Let $J=\{j_1,\ldots,j_{\sD+1}\}$, $j_1<\ldots<j_{\sD+1}$, and define  
$$R(k,\theta)=||(R_{j_1}(k,\theta),\ldots,R_{j_{\sD+1}}(k,\theta))||_1.$$
Furthermore, let $B_k(\theta)$ be  the $(\sD+1)\times(\sD+1)$ matrix defined by
$$B_k(\theta)=\begin{pmatrix} \frac{R_{j_1}(k-\sD+1,\theta)}{R(k-\sD+1,\theta)}&\cdots & \frac{R_{j_{\sD+1}}(k-\sD+1,\theta)}{R(k-\sD+1,\theta)}\\
\vdots &&\vdots\\
\frac{R_{j_1}(k,\theta)}{R(k,\theta)}&\cdots & \frac{R_{j_{\sD+1}}(k,\theta)}{R(k,\theta)} \\
1& \ldots &1
\end{pmatrix},\quad \theta\in(0,\theta_K].$$

 By Lemma \ref{lem:theta}, $\text{rank}(\mathcal{R}_k(\theta))=\delta+1$ for $0<\theta\le\theta_K$,  as $\theta(k)>\theta_K$. If $B_k(\theta)$ does not have full rank, one might therefore always exchange one of the first $\sD$ rows of $B_k(\theta)$ with the row in $\mathcal{R}_k(\theta)$ with index $k-\sD$ to obtain a matrix of full rank. While writing $B_k(\theta)$, we will assume its rank is full, potentially altered in the described way.  Empirical evidence suggests the rank of $B_k(\theta)$ generically is full without alterations  and that $B_{k(\sD+1)+i}(\theta)$ converges point-wise as $k\to\infty$ for each $i=0,\ldots,\sD$, but that the limit depends on $i$. In fact, numerical computations indicate the rows vary in a periodic way with period $\delta+1$.  
 
 \medskip
\begin{definition}
A   measure $\nu$ is said to be $\theta$\emph{-regular for $Q$}, if
\begin{itemize}
\item[1)] $\nu$ is $\theta$-invariant for $Q$ and $0<\theta\le\theta_K$,
\item[2)] $\limsup_k \phi(k)=0$, where $\phi(k)=\frac {\nu(k)}{R(k,\theta)}$, $k\ge\sA$,
\item[3)] $\liminf_k |\det(B_k(\theta))|>0$. 
\end{itemize}
\end{definition}

\medskip

For $0<\theta\le\theta_K$, any $\theta$-subinvariant measure for $Q$ is finite (Lemma \ref{lem:non-exist}), hence a $\theta$-regular measure for $Q$ might always be assumed to be a probability measure up to a normalisation constant.   2) implies that not all $R_{j_1}(k,\theta),\ldots,  R_{j_{\sD+1}}(k,\theta)$ have the same sign for large enough $k$, hence there  cannot be a $\theta$-regular measure for $Q$ for $\om_-=-1$ ($\sD=0$) as there is only one generating term in this case. 
Furthermore, 2) is trivially fulfilled if $R(k,\theta)$ is uniformly bounded in $k$ from below by a positive constant. However, this case appears empirically rare.   As alluded to earlier, numerical computations suggest 3) holds in generic examples.  Corollary \ref{cor:posneg}  shows that the sequences $R_{j_i}(\cdot,\theta)$, $j_i\in J$, take both signs.    
 
 \begin{theorem}\label{thm:regular}
For every $\theta\in(0,\theta_K]$, there exists at most  one $\theta$-regular measure for $Q$. If so, then $\nu_k\to \nu(J)$ for $k\to\infty$, where  
$$ \nu_k=B_k(\theta)^{-1}\begin{pmatrix} {\bf 0}\\ 1\end{pmatrix}$$ 
and $\nu(J)\in\R^{\sD+1}_{>0}$ is the normalised  generator of the $\theta$-regular measure, that is,   $\|\nu(J)\|_1=1$.
Here ${\bf 0}$ is a column vector of length $\sD$ with all entries zero.
 \end{theorem}
 
 \begin{proof}
 Since each entry of $B_k(\theta)$ belongs to $[-1,1]$, then there is a converging subsequence $B_{k_i}(\theta)\to B(\theta)$ as $k_i\to \infty$, for some $B(\theta)$ (for a specific $\theta$). Using 2) and 3), we have 
 as $k_i\to\infty$,
 \begin{align*}
 B_{k_i}(\theta) \nu(J)&\to B(\theta) \nu(J) =\begin{pmatrix} {\bf 0}\\ 1\end{pmatrix},\qquad
 \nu(J)= B(\theta)^{-1}\begin{pmatrix} {\bf 0}\\ 1\end{pmatrix},\quad \text{for all}\quad n\ge N.
 \end{align*}

As this holds for any $\theta$-regular measure for $Q$, then there can at most be one.
 We   note that the second equality holds irrespectively the chosen subsequence, in particular, it does not depend on the limit matrix $B(\theta)$.
For the second part we prove that any converging subsequence, $\nu_{k_i}\to\widetilde \nu$, for $k_i\to\infty$, fulfils $\widetilde \nu=\nu(J)$, where is $\nu_{k_i}$ is a normalised kernel vector,
\begin{align*}
 B_{\ell_i}(\theta)\nu_{k_i} &=\begin{pmatrix} {\bf 0}\\ 1\end{pmatrix}.  \end{align*}
 Pick a subsequence $(\ell_i)_{i\in\N}\subseteq (k_i)_{i\in\N}$, such that $B_{\ell_i}(\theta)\to \widetilde B(\theta)$ as $\ell_i\to \infty$ for some $\widetilde B(\theta)$. Then,   as $\ell_i\to\infty$,
 \begin{align*}
 B_{\ell_i}(\theta)\nu_{\ell_i} &=\begin{pmatrix} {\bf 0}\\ 1\end{pmatrix},\qquad \nu_{\ell_i}=B_{\ell_i}(\theta)^{-1}\begin{pmatrix} {\bf 0}\\ 1\end{pmatrix}\to \widetilde \nu= \widetilde B(\theta)^{-1}\begin{pmatrix} {\bf 0}\\ 1\end{pmatrix}.
  \end{align*}
  From the first part of the proof, the last term does not depend on the limit matrix $\widetilde B(\theta)$, so $\widetilde \nu=\nu(J)$, and the proof is completed.
 \end{proof}

\section{Extremal QSDs}\label{sec:characK}

In the following, we   characterise Kingman's parameter $\theta_K$ for $(\Omega,\cF)$ through finite truncations of the $q$-matrix $Q$ using the  Perron-Frobenius theory for \emph{infinite irreducible non-negative} matrices   \cite{SENETA,KITCHENS}.    In particular, we will show that    there is a sequence of polynomials, $\rho_k(\theta)$,   $k\ge N>\sB+\sD$ (for some $N\in\N$), derived from the truncated matrices,  such that the smallest  real root, $\theta(k)$, of $\rho_k$ is strictly positive and $\theta(k)\downarrow \theta_K$ as $k\to\infty$. This characterisation  is similar to the well known characterisation of $\theta_K$ for BD processes in terms of orthogonal polynomials.  Based on the approximation of  Kingman's parameter, one can show that the generators of the associated finite state CTMCs converge to that of the given infinite state CTMC associated with $(\Omega,\cF)$. It further forces the normalised $\theta(k)$-invariant measures of the sequence of finite CTMCs to converge to a ($\theta_K$-invariant) extremal QSD due to the continuous dependence of QSDs on their generators in terms of \eqref{Eq-3}.  We thus demonstrate that an extremal QSD exists, but it might not be unique.
  
We assume throughout the section that assumption  ({\bf A1})--({\bf A4}) hold for $(\Omega,\cF)$, in addition to the assumptions of Section \ref{sub:QSD}.  In particular, we assume the Markov chain is absorbed with certainty.

\subsection{Finite approximation of the Perron  value}

 For a finite or infinite matrix $M=(m_{ij})_{i,j\in A^c}$, let $M(n)$ be the north-west corner of $M$ of dimension $(n-\sA+1)\times (n-\sA+1)$, provided $n\ge\sA$ is smaller than the number of rows and columns of $M$. 
A non-negative matrix, finite or infinite, is \emph{$M$-irreducible}  ($M$ for matrix) if for any row and column indices, $i, i'$, there  are elements $m_{i_j,i_{j+1}}>0$, $j=0,\ldots,k-1\in\N$ of $M$, such that $i_0=i$, $i_k=i'$. In particular, if all entries of $M$ are positive, then the matrix is $M$-irreducible. 

One can assign a positive value, called the Perron value to   an $M$-irreducible matrix \cite{SENETA,KITCHENS}. If the matrix is  finite, then the Perron value  coincides with the largest (real) eigenvalue of the matrix  \cite{KITCHENS}, typically referred to as the Perron-Frobenius eigenvalue. For an infinite $M$-irreducible matrix $T$, the Perron value  \cite[Sec.7.1]{KITCHENS}  is defined as 
\begin{align}\label{eq:perron}
\lambda&=\sup_n \sqrt[n]{(T^n)_{ii}}, 
\end{align}
where $i$ is any row (or column) index, hence the Perron value is independent of $i$ \cite{KITCHENS}.
Supremum might be replaced by $\lim_{n\to\infty}$.

A result of \cite[Eqn 49]{Kingman63} states that the Perron  value $\lambda_t$ of the transition matrix $P_t$ at time  $t>0$ relates to Kingman's parameter $\theta_K$ through  
\begin{equation*}
\lambda_t=e^{-\theta_K t},\quad t>0.
\end{equation*}
It is a key insight in the following development.  

We list some useful properties of  $M$-irreducible matrices and their Perron values in  Appendix \ref{app:A2}, and start out with  a few results on the relationship between $P_t$ and finite truncations of $P_t$ and $Q$.

\begin{lemma}\label{lem:pf1}
Let $P_t(n)$ be the north-west corner of $P_t$. Furthermore, let  $\lambda_t(n)$ be the Perron  value of $P_t(n)$ and  $\lambda_t$ be the Perron  value of $P_t,$  $t>0$. Then, $\lambda_t(n)<\lambda_t(n+1)$ and $\lambda_t(n) \uparrow \lambda_t\le1$ for $n\to\infty$.
\end{lemma}

\begin{proof}
It follows from \cite[Thm 6.8]{SENETA} that $\lambda_t(n)<\lambda_t(n+1)$ and $\lambda_t(n)\uparrow \lambda_t$ for $n\to\infty$, since $P_t$ and $P_t(n)$ are $M$-irreducible matrices (in this case, all entries are positive for all $t>0$). Furthermore,  since $P_t$   is substochastic, then $ \lambda_t\le1$ always. 
\end{proof}

We  will derive a statement similar  to Lemma \ref{lem:pf1}  in terms of   the $q$-matrix. For this, we  consider  the restricted Markov chain with $q$-matrix $Q(n)$, $n\in\N_0$. It has absorbing set $A_n=A\cup\{n+1,n+2,\ldots\}$, but the chain might not   be irreducible on $\N_0\!\setminus\! A_n$, since some states in $\N_0\!\setminus\! A_n$ may be accessible from each other \emph{only} via states in $A_n$.   According to Lemma \ref{lem:pf2} (and Lemma \ref{lem:pf2simple} for a sharpening in some special cases), there exists $N\in\N_0+\sA$, such that the restricted (finite) Markov chain is irreducible (and open) on $\N_0\!\setminus\!A_n$, and the matrices $U^n_t=\exp(Q(n) t)$, $n\ge N$, are   positive and $M$-irreducible for $t>0$. Furthermore, the restricted Markov chain is absorbed into $A_n$ with certainty. 

According to Lemma \ref{lem:pf2}, one might choose $N$ to be
\begin{equation}\label{eq:N}
N=\max\{\si_\om|\om\in\Omega\}+\om_*.
\end{equation}
 If $\om_-=-1$ or $\om_+=1$, then a smaller best possible $N$ works, see Lemma \ref{lem:pf2simple}.  
 
\begin{lemma}\label{lem-k}
 Let $N\in \N_0+\sA$ be as in Lemma \ref{lem:pf2}.
Furthermore,  let  $\mu_t(n)$ be the Perron  value of $U^n_t$,  $t>0$, $n\ge N$. Then, $\mu_t(n)\le\lambda_t(n)$ and $\mu_t(n) \uparrow \lambda_t$ for $n\to\infty$.  
\end{lemma}

The proof of the lemma is in  Appendix \ref{app:A4}.  Similar statements can be found in the literature, for example \cite{SENETA2,BH}, where it is proven that  an increasing sequence of states $(C_n)_{n\ge0}$ exists with the property   that the semi-group associated with the CTMC constructed from the $q$-matrix restricted to the states $C_n$, is $M$-irreducible for all $n\ge0$. However, for our purpose, we require that $C_n=\{\sA,\ldots,n\}$  for all $n\ge N$, which cannot be guaranteed from previous results (known to us).

 Since $\lambda_t=e^{-\theta_K t}$, then the lemma  
 provides  means to approximate $\theta_K$ from finite truncations of $Q$. As the Perron value coincides with the largest real eigenvalue for a finite $M$-irreducible matrix  \cite{JOR}, then   $\mu_t(k)=e^{-\theta(k) t}$, or 
\begin{equation}\label{eq:thetak}
\theta(k)=-\frac1t\log(\mu_t(k)), 
\end{equation}
where $-\theta(k)$ is the corresponding eigenvalue of $Q(k)$.

\subsection{Existence of an extremal QSD} 

We use the results of the previous subsection to demonstrate the existence of an extremal QSD. First we state a lemma. 

 \begin{lemma}\label{lem:cond}
 Assume $\nu$ is a QSD for $P$. Then,  condition \eqref{eq:thetaCond} is equivalent to
 \begin{align} \label{eq:model}
\theta&=  \sum_{n=0}^{\sD} \sum_{\ell= n+1}^{\sD+1}\lambda_{-\ell}(n+\sA)\nu(n+\sA).
\end{align}
\end{lemma}

\begin{proof}
If $n\ge {\sA+\sD}+1$, then  $n+\om\ge n+\om_-\ge {\sA+\sD}+1+\om_-=\sA\not\in A$. Hence, it is only possible to jump to $A$ in one step from the states  $\sA\le n\le{\sA+\sD}$. 
\end{proof}
   
\begin{lemma}\label{lem:theta}
Let $N\in \N_0+\sA$ be as in \eqref{eq:N} 
and let $J=\{j_1,\ldots,j_{\sD+1}\}$ be   arranged with elements in increasing order.  Furthermore, for $\theta>0$, define 
$$\mathcal{R}_k(\theta)=\begin{pmatrix} R_{j_1}(k+1,\theta)&\cdots & R_{j_{\sD+1}}(k+1,\theta)\\
\vdots &&\vdots\\
R_{j_1}(k+\sD+1,\theta)&\cdots & R_{j_{\sD+1}}(k+\sD+1,\theta)
\end{pmatrix},\quad \rho_k(\theta)= \det(\mathcal{R}_k(\theta));$$  
for all $k\ge N$, and let $\theta(k)$ be the smallest $\theta$ for which  $\mathcal{R}_k(\theta)$ is singular, that is, $\theta(k)$ is the smallest root of $\rho_k(\theta)$. Then, $\text{rank}(\mathcal{R}_k(\theta(k)))=\sD$ and there is a unique right eigenvector $\nu_k(J)$ with positive entries associated with the simple eigenvalue zero. Moreover, $\theta(k)>\theta(k+1)$ and $\theta(k)\downarrow \theta_K>0$ as $k\to\infty$.   
\end{lemma}

\begin{proof}
 By Lemma \ref{lem:pf2},   the matrices $U^k_t=\exp(Q(k ) t)$, $k\ge N$, are $M$-irreducible for $t>0$, and have all entries positive. Note that $N>\sB+\sD$ (Lemma \ref{lem:pf2}).
 
   The eigenvector equation  for the   truncated matrix is 
  \begin{equation}\label{eq:solu0}
u_k^\intercal Q( k)=-\theta u_k^\intercal,\quad\text{or, equivalently,} \quad u_k^\intercal U^k_t=e^{-\theta t}u_k^\intercal, \quad t\ge0,
\end{equation}  
since the     state space is finite \cite{JOR}. This further implies $\theta>0$, because $U^k_t$, $k\ge N$, is (strictly) substochastic, hence $e^{-\theta t}<1$. Equation \eqref{eq:solu0} is similar to the eigenvector equation of the full matrix $Q$, except for the equations corresponding to the last $\sD+1$ columns of $Q(k)$, where some non-zero terms of $Q$ are `missing' in $Q(k)$. To make this  precise, consider \eqref{eq:master2} for $Q$, evaluated in $n =k+i$, $i=0,\ldots,\sD$,   corresponding to the last $\sD+1$ columns of $Q(k)$ (note that the index in  \eqref{eq:master2} is shifted by $\sD$)
\begin{align}
 -\theta\,u( k+i-\sD) &=     \sum_{\ell=-1}^{\om_*} g_\ell( k+i)u( k+i-\ell)\nonumber \\
&=     \sum_{\ell=-1}^{i-1} g_\ell( k+i)u( k+i-\ell)  +  \sum_{\ell=i}^{\om_*} g_\ell( k+i)u( k+i-\ell).\label{eq:Qk}
\end{align}
The right hand side is the inner product of $u$ with the column of $Q$ corresponding to the state $ n=k +i$, $i=0,\ldots,\sD$. The eigenvector equations for $Q(k)$ does not contain the first sum in \eqref{eq:Qk}. The  eigenvector equations corresponding to the remaining columns (other than the last $\sD+1$ columns) are identical to those of $Q$.

Any $\theta\in\R$ and any generator $u(J)\in\R^{\sD+1}$ define  recursively  an eigenvector of $Q$. This is not the case for $Q(k)$. Choose $\theta$ to be an eigenvalue of $Q(k)$ and let $u_k(J)$ be the entries with coordinates in $J$ of an  eigenvector for $\theta$ wrt $Q(k)$.  Then, the first sum in \eqref{eq:Qk}, concerning contributions from the states $ k+i-\ell\ge  k+1$, must evaluate to zero as this sum is not in \eqref{eq:solu0}. Hence, a  left eigenvector $u_k$ (of length $ k-\sA+1$) of $Q( k)$ for $\theta>0$  fulfils  
\begin{align}\label{eq:solu1}
 u_k&=\sum_{j\in J} u_k(j) (R_j(\sA,\theta),\ldots,R_j( k,\theta)),\\
 0&= \sum_{\ell=-1}^{i-1} g_\ell( k+i)\sum_{j\in J} u_k(j) R_j( k+i-\ell,\theta),  \quad i=0,\ldots,\sD,
 \label{eq:solu2}
 \end{align} 
where $u_k(J)\in\R^{\sD+1}$ is   not necessarily positive,  and the sums over $j$ are obtained using \eqref{Eq-3} in Theorem \ref{th-1}.  
 Since $ k\ge N>\sB+\sD$, then $u_k(J)$ is uniquely given from $u_k$,  as $R_j(n,\theta)=\delta_{nj}$, $n,j\in J$, are linear independent, see   \eqref{eq:gamma2}. 
 
 Let $ \widetilde V_{ki}(\theta)$ denote the polynomial on the right hand side of \eqref{eq:solu2}, 

 \begin{equation*}
 \widetilde V_{ki}(\theta)=\sum_{\ell=-1}^{i-1} g_\ell( k+i)\sum_{j\in J}  u_k(j) R_j( k+i-\ell,\theta),\quad i=0,\ldots,\sD.
 \end{equation*}
 The condition   $\widetilde V_{ki}(\theta)=0$ for $i=0,\ldots,\sD$, is equivalent to the condition
 \begin{equation}\label{eq:V}
 V_{ki}(\theta)=\sum_{j\in J}  u_k(j) R_j( k+i,\theta)=0,\quad i=1,\ldots,\sD+1,
 \end{equation}
 noting that $g_{-1}( k+i)=\lambda_{\om_-}( k+i+1)>0$ for $ k\ge \sB+\sD$ and $i=0,\ldots,\sD$; that is, there is a linear bijection from $(V_{k1},\ldots,V_{j,\sD+1})$ to $(\widetilde V_{k0},\ldots,\widetilde V_{j,\sD})$. Equation \eqref{eq:V} is equivalent to $\mathcal{R}_k(\theta)u_k(J)=0$.

The  Perron  value $\mu_t(k)$ of $U^k_t$, which is $M$-irreducible, is the largest positive eigenvalue of  $U^k_t$ (strictly smaller than one),  that is, the smallest positive  value $\theta(k)$ of $\theta$ solving \eqref{eq:solu1}-\eqref{eq:solu2}  for some generator $\nu_k(J)\in \R^{\sD+1}$,  since $\theta(k)=-\frac1t\log(\mu_t(k))$, see \eqref{eq:thetak}.  The corresponding left eigenvector, $ \nu_k$, is positive and unique (up to a scalar), since $U^k_t$ is substochastic. This  implies (trivially) that the generator $\nu_k(J)$  is entry-wise positive, and that the kernel of $\mathcal{R}_k(\theta(k))$ is one-dimensional.

That $\theta(k)>\theta(k+1)$ and $ 0< \theta(k)\downarrow \theta_K$ as $k\to\infty$ follow  from Lemma \ref{lem:pf1}, Lemma \ref{lem-k} and \eqref{eq:thetak}. That $\theta_K>0$ will follow from Theorem \ref{cor:extremal}.
 Furthermore, as $\theta>0$ for a solution to exist, then there cannot be a common non-positive real root of \eqref{eq:solu2} for any generator. 
  \end{proof}

 \begin{theorem}\label{cor:extremal} 
 Under the assumption of Lemma \ref{lem:theta}, let $\nu_*(J)$ be an accumulation point of the sequence $(\nu_k(J))_{k\ge N}$.  
Then,
$$\nu_*(n)=\sum_{j\in J} \nu_*(j) R_j(n,\theta_K),\quad n\ge\sA,$$
defines (after normalisation) a non-zero probability measure on $\N_0+\sA$, which   is $\theta_K$-invariant for $Q$ and for $P$, hence it is an extremal QSD.
\end{theorem}

\begin{proof}
   Assume w.l.o.g.~that the generators $\nu_k(J)$ are probability vectors for all $k\ge N$. By tightness,  it follows that there is a converging subsequence of generators,   
  $$ \nu_{k_i}(J)\to  \nu_*(J)\quad \text{for}\quad i\to\infty, $$
  for some  probability vector  $ \nu_*(J) \in\R^{\sD+1}_{\ge0}$. Consequently, for $ k_i \ge \max(N,n)\ge\sA$,    
  $$\nu_{k_i}(n)=\sum_{j\in J} \nu_{k_i}(j) R_j(n,\theta(k))\to \sum_{j\in J}  \nu_*(j) R_j(n,\theta_K)=\nu_*(n),$$ 
  which is non-negative since $  \nu_{k_i}(n)>0$ for   $ k_i \ge \max(N,n)$.   Hence, $\nu_*$ is a non-zero measure on $\N_0+\sA$. Theorem \ref{th-1} implies the measure is $\theta_K$-invariant for $Q$, hence by Lemma \ref{lem:nonzero},  $\nu_*$ is strictly positive. By Lemma \ref{lem:non-exist}, the measure is finite.
   In the following, for notational convenience, we   drop the index $i$ on the subsequence and write $k$ rather than $k_i$.

To show $\theta_K$-invariance for $P$ of a probability measure, we need condition  \eqref{eq:thetaCond} to hold,  in addition to $\theta_K$-invariance for $Q$.   
 Recall that for  finite Markov chains, $\theta_K$-invariance for $P$ and $\theta_K$-invariance for $Q$ are equivalent, in which case condition \eqref{eq:thetaCond} is automatically fulfilled  \cite[Prop 4.3]{QSD} \cite{nairPollett}. Consider the finite Markov chain given by the $q$-matrix $Q( k)$ with absorbing set $A\cup\{ k+1,\ldots\}$. Then, using \eqref{eq:thetaCond}, rephrased as \eqref{eq:model} in Lemma \ref{lem:cond}, 
 $$ \theta(k)\ge  \sum_{n=0}^{\sD} \sum_{\ell= n+1}^{\sD+1}\lambda_{-\ell}(n+\sA)\nu_k(n+\sA), $$
leaving out the terms related to the states  $\ge k+1$. Hence, taking the limit as $k\to\infty$,
 $$ \theta_K\ge \sum_{n=0}^{\sD} \sum_{\ell= n+1}^{\sD+1}\lambda_{-\ell}(n+\sA)\nu_*(n+\sA), $$
 which shows positivity of $\theta_K$.
Since $\nu_*$ is $\theta_K$-invariant for $Q$, then $\nu_*$ is also $\theta_K$-subinvariant for $Q$ and for $P$ (Section \ref{sub:QSD}), and  thus 
  $$ \theta_K\le \sum_{n=0}^{\sD} \sum_{\ell= n+1}^{\sD+1}\lambda_{-\ell}(n+\sA)\nu_*(n+\sA). $$
\cite[Thm 3.3]{nairPollett}.   Note that \cite[Thm 3.3]{nairPollett} assumes that the minimal solution is honest  and that the forward equation is fulfilled, both of which are fulfilled based on the assumptions of Section \ref{sub:QSD} (in particular absorption with certainty  \cite[proof of Thm 3.3(ii)]{HWX}).  Hence, equality holds and $\nu_*$ is  also  $\theta_K$-invariant for $P$, thus $\nu_*$ is an extremal QSD.  
\end{proof}

\subsection{Existence of a $\theta_K$-invariant   vector for $Q$}

A  result similar to Lemma \ref{lem:theta} holds for $\theta_K$-invariant   vectors for  $Q$.

\begin{lemma}\label{lem:theta2}
Let $N\in \N_0+\sA$ be as in Lemma \ref{lem:pf2} and let $J=\{j_1,\ldots,j_{\sD+1}\}$ be   arranged with elements in increasing order.  Furthermore, for $\theta>0$, define 
$$\mathcal{S}_k(\theta)=\begin{pmatrix} S_{j'_1}(k+1,\theta)&\cdots & S_{j'_{\sE+1}}(k+1,\theta)\\
\vdots &&\vdots\\
S_{j'_1}(k+\sE+1,\theta)&\cdots & S_{j'_{\sE+1}}(k+\sE+1,\theta)
\end{pmatrix},\quad \sigma_k(\theta)= \det(\mathcal{S}_k(\theta));$$  
for all $k\ge N$, and let $\widehat\theta(k)$ be the smallest $\theta$ for which  $\mathcal{S}_k(\theta)$ is singular, that is, $\widehat\theta(k)$ is the smallest root of $\sigma_k(\theta)$. Then, $\text{rank}(\mathcal{S}_k(\widehat\theta(k)))=\sE$ and there is a unique right eigenvector $w_k(J)$ with positive entries associated with the simple eigenvalue zero. Moreover, $\widehat\theta(k)>\widehat\theta(k+1)$ and $\widehat\theta(k)\downarrow \theta_K>0$ as $k\to\infty$.   
\end{lemma}

 \begin{theorem}
  Under the assumption of Lemma \ref{lem:theta}, let $w_*(J)$ be an accumulation point of the sequence $(w_k(J))_{k\ge N}$.   Then,
$$w_*(n)=\sum_{j\in J'} w_*(j) S_j(n,\theta_K),\quad n\ge\sA,$$
defines   a non-zero vector on $\N_0+\sA$, which   is $\theta_K$-invariant for $Q$. In addition, the entries of $w_*(n)$ are uniformly bounded from below by a positive value, which is independent of $n$.
\end{theorem}

 Note that $(  \theta(k)  )_{k\ge N}$ and $( \widehat{\theta}(k) )_{k\ge N}$ are generically different. Hence, based on the above two results, one may approximate $\theta_K$ by two different means. 
  \section{Special cases}

  \subsection{Skip-free Markov chains to the left} \label{sec:skipleft}

An explicit iterative formula for QSDs can be derived from Theorem \ref{th-1} for   
skip-free Markov chains to the left.

\begin{corollary}\label{cor-skipfree}
Assume $\omega_-=-1$, that is, $\sA= \sB$ and $\sD=0$. Then, a probability distribution  $\nu$ on $\N_0+\sA$ is a QSD     if and only if 
\begin{align*}
\theta&= \nu(\sA)\lambda_{-1}(\sA), \\
\nu(n)&=\nu(\sA)R_\sA(n,\theta)=\frac\theta{\lambda_{-1}(\sA)}R_\sA(n,\theta),\quad \text{for}\quad n\ge \sA.
\end{align*}
In particular, this is the case for $\theta=\theta_K$. For given $0<\theta\le\theta_K$, there can at most be one QSD. The extremal QSD is unique. 
\end{corollary}

\begin{proof}   Since $\om_-=-1$, then  $\sD=0$, see Table \ref{tab:tab1}.  Also, since $\Omega_-=\{\om_-\}$, then $\si_{\om_-}=\sA$ and   $\sA=\sB$. Consequently, $\nu(n)=\nu(\sA)R(n,\theta)$, $n\ge \sA$, from Theorem \ref{th-1}.    
 By Corollary \ref{cor:extremal}, there exists a QSD for $\theta=\theta_K$. Uniqueness is straightforward.
   \end{proof}

We have $R_\sA(n,\theta_K)>0$  for all $n\ge\sA$. In contrast, for $\theta< \theta_K$, we find $R_\sA(\sA,\theta)=1$ (always) and $R_\sA(n,\theta)>0$  for all $n\ge N$ (defined in Lemma \ref{lem:pf2simple}), since $\rho_n(\theta)=R_\sA(n,\theta)$ has no zeroes for $\theta<\theta_K\le \theta(n)$ by Lemma \ref{lem:theta}. If $R_\sA(n,\theta)\ge0$ for all $n\ge\sA$ and $\theta<\theta_K$, then $\sum_{n\ge\sA}R_\sA(n,\theta)<\infty$ for $\theta>0$ and $\sum_{n\ge\sA}R_\sA(n,\theta)=\infty$ for $\theta<0$ (Section \ref{sub:QSD}). If $\theta=0$, either might happened.

Corollary \ref{cor-skipfree} embraces the classical BD process characterisation.  Let  $\cT=\{-1,1\}$. Then $\sA=\sB=1$ (so that $\nu$ lives on $\N$, if it exists), and 
$$\nu(n)=\frac{\theta}{\lambda_{-1}(1)}R_1(n,\theta),\quad R_1(n,\theta)=\pi_n \psi_{n-1}(\theta),\quad n \ge 1,$$
where $\psi_n$, $n\ge0$, are   orthogonal polynomials \cite{QSD}, fulfilling 
$$\psi_1(\theta)=1,\quad \psi_{n+1}(\theta)=\frac {\lambda_{1}(n)+\lambda_{-1}(n)-\theta}{\lambda_{1}(n)}\psi_n(\theta)-  \frac{\lambda_{-1}(n)} {\lambda_{1}(n)} \psi_{n-1}(\theta),$$ 
and 
$$\pi_1=1,\quad \pi_n=\frac{\lambda_1(1)\cdots\lambda_1(n-1)}{\lambda_{-1}(2)\cdots\lambda_{-1}(n)},\quad n \ge 2.$$
From the recursion for $\psi_n$, it follows that $S_1(n,\theta)=\psi_n(\theta)$.

\subsection{Skip-free Markov chains to the right}\label{sec:skipright}

Dual to Section~\ref{sec:skipright}, an explicit iterative formula for $\theta$-invariant vectors  can be derived from Theorem \ref{th-1x} for   skip-free Markov chains to the \emph{right}.

\begin{corollary}  \label{cor-skipfreeVec}
Assume $\omega_+=1$, that is, $\sA= \sG$ and $\sE=0$. Then, a positive vector  $x$ on $\N_0+\sA$ is $\theta$-invariant for $Q$     if and only if 
\begin{align*}
x(n)&=x(\sA)S_\sA(n,\theta),\quad \text{for}\quad n\ge \sA.
\end{align*}
In particular, this is the case for $\theta=\theta_K$. For given $0<\theta\le\theta_K$, there can at most be one  $\theta$-invariant     vector (up to a scalar) for $Q$.
 For  $\theta\le 0$, the sequence $S_\sA(\cdot,\theta)$ is positive and increasing in $n\ge\sA$.
\end{corollary}

\begin{proof}
The proof is by induction. For $n=\sA$, we have $S_\sA(\sA,\theta)=1>0$, so it is positive. Assume $1\le S_\sA(\sA,\theta)\le \ldots\le S_\sA(n,\theta)$ for some $n\ge\sA$. Then, from \eqref{eq:gammavector} and \eqref{eq:hkn},
\begin{align*}
 S_\sA(n+1,\theta) &=\frac{-1}{h_{-1}(n)}\left(\sum_{k=0}^{-\om_-}h_k(n) \,S_\sA(n-k,\theta)+\theta\, S_\sA(n-\sE,\theta)\right),\\
&\hspace{-1.5cm}\lambda_1(n)(S_\sA(n+1,\theta)-S_\sA(n,\theta))\\
&= -\theta \, S_\sA(n,\theta)+ \sum_{k=1}^{-\om_-}\lambda_{-k}(n) \,\big(S_\sA(n,\theta)- S_\sA(n-k,\theta)\big),
 \end{align*} 
 which implies $S_\sA(n+1,\theta)\ge S_\sA(n,\theta)$ for $\theta\le0$.
\end{proof}

 Similarly to the case of skip-free chains to the left, we have $S_\sA(n,\theta_K)>0$  for all $n\ge\sA$, and for $\theta< \theta_K$, it holds that 
$S_\sA(n,\theta)>0$  for all $n\ge N$ (defined in Appendix \ref{app:A2}),  by virtue of Corollary \ref{cor-skipfreeVec} and that $\sigma_n(\theta)=S_\sA(n,\theta)$ has no zeroes for $\theta<\theta_K\le \theta(n)$ (see Lemma \ref{lem:theta2}).

For BD processes, we have $-\om_-=\om_+=1$ and $S_1(n,\theta)=\psi_n(\theta)$  (see Section \ref{sec:skipleft}), and we retrieve the well-known result that $S_1(n,\theta)$ is increasing in $n\ge1$ for non-positive $\theta$ \cite{QSD}.

\section{Exponential time to absorption and independence}

  For a BD process, if $\nu$ is a QSD for some $\theta>0$, then always  $\PP_\nu(\tau_A>t)=e^{-\theta t}$ for all $t\ge0$. The reverse holds too: If  there exists some $\theta>0$ such that $\PP_\nu(\tau_A>t)=e^{-\theta t}$ for all $t\ge0$, then $\nu$ is a QSD \cite[Prop 5.6]{QSD}.  
  In general, the first implication holds \cite[Thm 2.2]{QSD}, and furthermore, $\tau_A$ and $X_{\tau_A}$ are independent random variables under $\nu$ \cite[Thm 2.6]{QSD}.  In other words, if the Markov chain is initially distributed as a QSD, then the time to absorption is exponentially distributed, and this random time  is independent of the absorbing state.  We will prove a partial reverse to that, building on the representation \eqref{eq:master2}.
  
In preparation for the theorem,  if $\tau_A$ and $X_{\tau_A}$ are independent random variables under $\nu$, then the   probabilities $\PP_\nu(X_t=j)$, $j\in A$, might be computed in two different ways:  
\begin{align}
\PP_\nu(X_t=j)&=\PP_\nu(\tau_A\le t, X_{\tau_A}=j)=(1-e^{-\theta t})\PP_\nu(X_{\tau_A}=j),\quad j\in A,\label{eq:bi1}\\
\PP_\nu(X_t=j)&=\sum_{k=\sA}^{\sA+\sD} \lambda_{j-k}(k)\int_0^t \PP_\nu(X_s=k)ds, \quad j\in A. \label{eq:bi2} 
\end{align}
We use \eqref{eq:bi1}-\eqref{eq:bi2} to obtain an expression in $\theta$ for the probability $\PP_\nu(X_t=n)$, when $n$ is an exit state. Assuming there are $\sD+1$   exit states will  allow  us to conclude that $\nu$ is $\theta$-invariant for $Q$.

One might  assume that  every absorbing state  has a \emph{unique} source that is one-step away from it, by simply extending the absorbing set to
 $$\widehat A=\{ (j,\om) \ | \ j\in A, \om\in\Omega_-,\lambda_\om(j-\om)>0\},$$
that is,   each absorbing state is mapped to  a pair consisting of the state and the jump vector leading to the state. The  state space $\widehat{N}$ is the union of the non-absorbing states  $A^c$ and $\widehat{A}$.  Denote the  process on $\widehat N$ by $(\widehat X_t)_{t\ge 0}$.  Then, $\tau_{\widehat A}=\tau_A$ and furthermore, $\widehat X_t=X_t$ if and only if  $X_t\not\in A$ (equivalently $\widehat X_t\not\in\widehat A$).    
 Moreover,   $\nu$ is a QSD for  $(X_t)_{t\ge 0}$ if and only if $\nu$ is a QSD for $(\widehat X_t)_{t\ge 0}$, which follows from the definition of a QSD \eqref{eq:nuQSD}:
\begin{align*}
\nu(B)&=\PP_\nu(X_t\in B\, |\, t<\tau_A)=\PP_\nu(\widehat X_t\in B\, |\, t<\tau_{\widehat A}),\quad t\ge 0,\quad B\subseteq A^c.
\end{align*}
Hence, $\tau_A$ and $X_{\tau_A}$ are independent random variables under $\nu$ if and only if  $\tau_{\widehat A}$ and $\widehat X_{\tau_A}$ are independent random variables under $\nu$, as independence is a consequence of being a QSD \cite{QSD}. 
For the extended process, the sum in \eqref{eq:bi2} consists of only one term. The probabilities for the original chain is obtained by summing over $\om\in\Omega_-$ for $j\in A$. 
 
If there are $\sD+1$ exit states then the following reverse statement is established.

\begin{theorem}\label{thm:converse}
Let $\nu$ be a probability measure on $\N_0+\sA$ for which there exists $\theta>0$ such that $\PP_\nu(\tau_A>t)=e^{-\theta t}$ for all $t\ge0$. Then, condition \eqref{eq:thetaCond} is fulfilled. 

Furthermore, if  in addition,  
 the following two conditions  are fulfilled
\begin{itemize}
\item[1)]  $\tau_A$  and $X_{\tau_A}$ are independent random variables under $\nu$, and  
\item[2)]  the states $\sA,\ldots,\sA+\sD$ are   exit states, 
\end{itemize}
 then $\nu$ is a QSD with $0<\theta\le\theta_K$, and 
\begin{align}\label{eq:1minustheta}
  \PP_\nu(X_t=n)&=\nu(n) e^{-\theta t},\quad n\ge\sA.
\end{align}
In particular, if $\om_-=-1$ and $\PP_\nu(\tau_A>t)=e^{-\theta t}$, then $\nu$ is a QSD.
\end{theorem}

\noindent 
\emph{Remark: If $\si_{\om_-}\le\sA$, then the states $\sA,\ldots,\sA+\sD$ are exit states and the second requirement is automatically fulfilled. If $\sA<\si_{\om_-}\le\sA+\sD$, then the states $\si_{\om_-},\si_{\om_-}+1,\ldots,\sA+\sD$ are exit states. Hence,  we ask  for the states $\sA,\ldots,\si_{\om_-}-1$ to be exit states. If $\sA+\sD<\si_{\om_-}$, then there cannot be $\sD+1$ exit states.}

\medskip
\noindent
\emph{Remark: The second requirement implies $\si_{\om_-}\le\sA+\sD$, hence $\sB=\sA$ and the generating terms are $\nu(\sA),\ldots,\nu(\sA+\sD)$.  }

 \begin{proof}
For $i\in A^c, j\in\N_0$, the forward equation is 
  \begin{align}\label{eq:fe}
\dot{p}_{ij}(t)&=\sum_{\om\in\Omega}q_{j-\om, j} p_{i, j-\om}(t) - \sum_{\om\in\Omega} q_{j,j+\om}  p_{i j}(t).
  \end{align}
For $j\in \mathbb{N}_0$, define a sequence of  continuous  functions of $t$: 
$$f_{n,j}(t)=\sum_{\sA\le i\le n}\nu(i)\dot{p}_{ij}(t),\quad n \ge \sA.$$
 Since the sum over $\om\in\Omega$ in \eqref{eq:fe} is finite, $0\le p_{ij}(t)\le1$, and the $\nu(i)$s are non-negative and sum to one, then for   $j\in \mathbb{N}_0$, by the monotone convergence theorem, $\{f_{n,j}(t)\}_{n\ge\sA}$ is a sequence that converges to a bounded function $f_j(t)$, uniformly in $t$. We refer to this limiting argument  as the FE (forward equation) argument. Let 
 $$F_j(t) = \int_0^tf_j(s)ds,\quad j\in A.$$

For the first part, since $A$ is finite, we have 
$$F(t)\coloneq \sum_{j\in A} F_j(t) = \sum_{i\in A^c}\nu(i)p_{iA}(t)=\sum_{i\in A^c}\nu(i)\PP_i(\tau_A\le t)=\PP_\nu(\tau_A\le t)=1-e^{-\theta t},$$
 where $p_{iA}(t)=\sum_{j\in A}p_{ij}(t)$.  Since $A$ is finite, and $F$ is analytic  by the FE argument, 
$$\frac{dF}{dt}(0) = \sum_{i\in A^c}\sum_{j\in A} \nu(i)\lambda_{j-i}(i)=\theta,$$
  which is condition \eqref{eq:thetaCond}.

 For the second part,  applying \eqref{eq:bi1}-\eqref{eq:bi2} to the extended process  yields for $(j,\om)\in\widehat A$,
 \begin{equation*}
  \int_0^t \PP_\nu(\widehat X_s=j-\om)ds=c_{j,\om}(1-e^{-\theta t}), 
    \end{equation*}
      with $c_{j,\om}>0$, since $ \lambda_{\om}(j-\om)>0$ by assumption. 
   Summing over all $(j,\omega)\in\widehat A$ such that  $n=j-\om$    is an exit state, $n=\sA,\ldots,\sA+\sD$, t yields
  \begin{align}\label{eq:intP1}
  \int_0^t \PP_\nu( X_s=n)ds&=c_n(1-e^{-\theta t}).  
      \end{align}
 
To prove $\nu$ is a QSD, we  consider the forward equation   \eqref{eq:fe}. Multiplying by $\nu(i)$, summing over $i$, and evaluating in $j=n-\sD\ge\sA$, yields
 \begin{align}
 \frac{d}{dt}\PP_\nu(X_t=n-\sD)  &=\sum_{k=-1}^{\om_*}g_k(n) \PP_\nu(X_t=n-k),\label{eq:pijdiff1}
\end{align}
using the definition of $g_n(k)$ in \eqref{eq:gnk},
and by rearrangement,
 \begin{align}
 g_{-1}(n) \PP_\nu(X_t=n+1) &= -\sum_{k=0}^{\om_*}g_k(n) \PP_\nu(X_t=n-k)+ \frac{d}{dt}\PP_\nu(X_t=n-\sD)\label{eq:pijdiff} 
\end{align}
noting that $g_{-1}(n)=\lambda_{\om_-}(n+1)>0$ as $n\ge\sA+\sD$.  Equation \eqref {eq:pijdiff1} can be justified based on an FE argument. 

Differentiating \eqref{eq:intP1} yields $\PP_{\nu}(X_t=n)=c_n\theta e^{-\theta t}$,  and for $t=0$ by evaluation,  $c_n\theta=\nu(n)$. Inserting into \eqref{eq:pijdiff} leads inductively to
$$\PP_\nu(X_t=n )=\nu(n)e^{-\theta t},\quad \frac{d}{dt}\PP_\nu(X_t=n) =-\theta \nu(n)e^{-\theta t}$$
for $n\ge\sA$. Finally, note that with the above provisions,  \eqref{eq:pijdiff1} for $t=0$ is the same as \eqref{eq:master2} since $e^{-\theta t}\neq0$, hence $\nu$ is   $\theta$-invariant for $Q$. Since it also fulfils \eqref{eq:thetaCond} and is a probability measure, it is a QSD. Hence also $0<\theta\le\theta_K$. It follows that  \eqref{eq:1minustheta} holds for $n\ge \sA$.

If $\om_-=-1$, then $\sA=\si_{\om_-}$ and $X_{\tau_A}=\sA-1$ always, and the conclusion holds.
 \end{proof}

Consider the following two examples with $\sA=\sB=2$, $\sD=-\om_--1=1$, and $A=\{0,1\}$, hence the generating terms for a QSD are $\nu(2),\nu(3)$:

\begin{itemize}
\item[1)] $2\tS\ce{->[\lambda_{1}]}3\tS,$ $2\tS\ce{->[\lambda_{-2}]}0$ with exit states $2, 3$ and the theorem applies with $\si_{\om_-}\le\sA$.
\item[2)]  $2\tS\ce{->[\lambda_{1}]}3\tS,$ $3\tS\ce{->[\lambda_{-2}]}\tS$ with exit state $3$ and the theorem does not apply:  the condition $\sA<\si_{\om_-}\le\sA+\sD$ is fulfilled, but $2$ is not an exit state. However, following the steps of the proof of the theorem, we find  $\PP_{\nu}(X_t=3)=\nu(3)e^{-\theta t}$, $\PP_\nu(\tau_A\le t)=\PP_\nu(X_t=1)=1-e^{-\theta t},$ and  $\PP_\nu(X_t=0)=0$. 
\end{itemize}

It is unclear to us to what  extent 
Theorem \ref{thm:converse} holds more generally. However, we state the following \emph{complementary} statement  based on \cite[Prop 2.8]{QSD}, essentially establishing the theorem in the case the Markov chain can be constructed as a conditional chain of a chain with $\sD+1$ exit states:

\begin{theorem}
Let $(X_t)_{t\ge0}$ be a CTMC with $(\Omega,\cF)$ and let $E_1,E_2\subseteq A $ be    non-empty subsets of $A$, such that $E_1\cup E_2=A$. Then, the   process $(X_t)_{t\ge0}$ conditional on $X_{\tau_A}  \in E_j$ is Markovian on $A^c\cup E_j$ with absorbing set $E_j$, $j=1,2$. The conditional CTMC is identified with  $(  \Omega_{j}, \cF_{j})$, where $  \Omega_{j}=\Omega $ and  $\cF_{j}$ consists of the transition functions
$$ \lambda^j_{\om}(i)=\lambda_\om(i)\frac{ \PP_{i+\om}(\tau_A\in E_j)}{\PP_{i }(\tau_A\in E_j)},\quad i\in A^c,\quad\om\in\Omega,\quad j=1,2.$$
Furthermore, let $\nu$ be a probability measure on $A^c$. Define the probability measures on $A^c$ by
$$\nu_{j}(i)=\nu(i)\frac{\PP_{i }(\tau_A\in E_j)}{\PP_{\nu }(\tau_A\in E_j)}, \quad i\in  A^c,\quad j=1,2.$$

Let $\tau_j$ be the time until absorption into $E_j$, $j=1,2$. Then,  there exists $\theta>0$ such that $\PP_\nu(\tau_A>t)=e^{-\theta t}$ for all $t\ge0$, and such that  $\tau_A$  and $X_{\tau_A}$ are independent random variables under $\nu$, if and only if,  $\PP_{\nu_{j}}(\tau_A>t)=e^{-\theta t}$ for all $t\ge0$ and such that  $\tau_{j}$  and $X_{\tau_{j}}$ are independent random variables under $\nu_{j}$, $j=1,2$.

In particular, if there are   $\sD+1$    exit states of $(\Omega,\cF)$, then $\nu, \nu_{1}, \nu_{2}$ are QSDs.
\end{theorem} 

\begin{proof}
The Markovian structure   follows from  \cite[Prop 2.8]{QSD}. For the bi-implication, we first consider general $M$ and $B\subseteq E$,
\begin{align}\label{eq:generalB}
\PP_\nu(M,\tau_A\in B)&=\sum_{i\in A^c}\nu(i)\PP_i(M,\tau_A\in B)\nonumber \\
&=\sum_{i\in A^c}\nu (i)\frac{\PP_i(\tau_A\in E)}{\PP_\nu(\tau_A\in E)}\PP_i(M,\tau_A\in B)\frac{\PP_\nu(\tau_A\in E)}{\PP_i(\tau_A\in E)}\nonumber\\
&=\PP_\nu(\tau_A\in E)\sum_{i\in A^c}\nu_E (i)\PP_i(M ,\tau_A\in B | \tau_A\in E)\nonumber\\
&=\PP_\nu(\tau_A\in E)\PP_{\nu_E}(M ,\tau_A\in B | \tau_A\in E).
\end{align}
$\Rightarrow$ Using \eqref{eq:generalB} with $M=\{T>t\}$ and $B=E_j$, $B_j\subseteq E_j$, $j=1,2$,  
\begin{align*} 
\PP_\nu(T>t,\tau_A\in B_j)&=\PP_\nu(\tau_A \in E_j)\PP_{\nu_j}(T>t,\tau_A\in B_j  | \tau_A \in E_j),\\
\PP_\nu(T>t)\PP_\nu(\tau_A\in B_j)&=\PP_\nu(\tau_A \in E_j)\PP_\nu(T>t)\PP_{\nu_j}(\tau_A\in B_j  | \tau_A\in E_j). 
\end{align*}
As $\PP_\nu(\tau_A\in E_j)\not=0$ by assumption, then the   conditional distribution of $(T,\tau_A)$ given $\tau_A\in E_j$ under $\nu_j$ splits into a product of two terms depending on $t\in\R$ and $i\in E_j$, respectively, hence they are (conditional) independent random variables. Consequently, using independence 
\begin{align*}
\PP_\nu(T>t)\PP_{\nu_{j}}(\tau_A\in B_j  | \tau_A\in E_j)&=\PP_{\nu_{j}}(T>t,\tau_A\in B_j  | \tau_A \in E_j)\\
&=\PP_{\nu_{j}}(T>t | \tau_A \in E_j)\PP _{\nu_{j}}(\tau_A\in B_j  | \tau_A \in E_j),\\
\PP_{\nu_{j}}(T>t | \tau_A \in E_j)&=\PP_\nu(T>t)=e^{-\theta t},
\end{align*}
which concludes the first part.

\noindent
$\Leftarrow$ For the opposite statement, we find using \eqref{eq:generalB},
\begin{align*}
\PP_\nu(T>t)&=\PP_\nu(T>t,\tau_A\in E_1)+\PP_\nu(T>t,\tau_A\in E_2)\\
&=\PP_\nu(\tau_A\in E_1)\PP_{\nu_1}(T>t  | \tau_A\in E_1)+\PP_\nu(\tau_A\in E_2)\PP_{\nu_2}(T>t  | \tau_A\in E_2)\\
&=(\PP_\nu(\tau_A\in E_1)+\PP_\nu(\tau_A\in E_2))e^{-\theta t}=e^{-\theta t}.
\end{align*}
For the independence part, using $\PP_{\nu_j}(T>t| \tau_A\in E_j)=\PP_\nu(T>t)$ and \eqref{eq:generalB},
\begin{align*} 
\PP_\nu(T>t,\tau_A\in B_j)&=\PP_\nu(\tau_A \in E_j)\PP_{\nu_j}(T>t,\tau_A\in B_j  | \tau_A \in E_j),\\
&=\PP_\nu(\tau_A \in E_j)\PP_{\nu_j}(T>t| \tau_A\in E_j)\PP_{\nu_j}(\tau_A\in B_j  | \tau_A\in E_j)\\
&=\PP_\nu(\tau_A \in E_j)\PP_\nu(T>t)\PP_{\nu_j}(\tau_A\in B_j  | \tau_A\in E_j)\\
&=\PP_\nu(T>t)\PP_\nu(\tau_A\in B_j),
\end{align*}
and we are done. 
 
If there are   $\sD+1$    exit states, then it follows from Theorem \ref{thm:converse} that $\nu$ is a QSD. Then, it follows from   \cite[Prop 2.8]{QSD} that $\nu_1, \nu_2$ are QSDs.
  \end{proof}

\color{black}

\section{Numerics}

In this section, we collect some considerations on how to find $\theta$-invariant measures and vectors, and give some numerical examples.

Lemma \ref{lem:theta} (resp.~Lemma \ref{lem:theta2}) might be applied to determine $\theta_K$ by choosing large $k$ and approximating $\theta_K$ by $\theta(k)$, the smallest real root of  $\rho_k(\theta)$   (resp.~of $\sigma_k(\theta)$ for $\theta$-invariant vectors).   This approach becomes impractical in many cases as $\rho_k(\theta)$ (resp.~$\sigma_k(\theta)$) has degree increasing with $k$ and small  (resp.~large)  coefficients with varying signs. If $\sA=\sB$, then the degree of the polynomial is  $n=\lfloor k/(\sD+1)\rfloor$  (resp.~if $\sA=\sG$, then the degree is $n=\lfloor k/(\sE+1)\rfloor$), 
see  Appendix \ref{app:RS}. This  creates numerical problems as well as  problems for symbolic solvers.

For a specific value  of $0<\theta\le\theta_K$, one might approximate the generator using Theorem \ref{thm:regular},  provided a $\theta$-regular measure exists.  After determining the generator, the point masses $\nu(n)$ for different values of $n\ge\sA$ might be calculated using Theorem \ref{th-1}. Whether or not $\nu$  approximates a QSD follows by checking positivity of $\nu(n)$   and the condition  in Lemma \ref{lem:cond}: 
\begin{equation}\label{eq:theta(v)}
\theta(\nu):=  \sum_{n=0}^{\sD} \sum_{k= n+1}^{\sD+1}\lambda_{-k}(n+\sA)\nu(n+\sA).
\end{equation}  
Computationally, this approach is very simple.

Numerically, we have found that even for $\theta>\theta_K$, a unique normalised kernel vector as in Theorem \ref{thm:regular} exists in many cases. This suggests an iterative procedure  to determine $\theta_K$. If a unique $\theta_K$-regular QSD exists (that is,  the extremal QSD), then $\theta_K$ might be found by iteratively computing the following   steps:

\begin{algorithm}\caption{}
\begin{itemize}
\item[i)] Initialise $\theta_0$. Let   $\epsilon>0$ be a  predefined error threshold.
\item[ii)] Assume $\theta_n$, $n\ge0$, is given. Determine the generator $\nu_n(J)$ and  $\nu_n(\sA), \ldots,\nu_n(N)$ for some (large) $N\ge\sA$, normalised to one, using Theorem \ref{thm:regular} and Theorem \ref{th-1}.
\item[iii)] Compute   $\theta(\nu_n)$, as in \eqref{eq:theta(v)}.
\item[iv)] If $|\theta(\nu_n)-\theta_n|<\epsilon$,   then  stop and set $\theta_K=\tfrac12(\theta_n+\theta(\nu_n))$.
\item[v)] Otherwise set $\theta_{n+1}=\tfrac12(\theta_n+\theta(\nu_n))$ and go to ii).
\end{itemize}
\end{algorithm}

We   argue heuristically for the  performance of the algorithm. Based on $\theta_n$, an approximation to the generator is found. The corresponding `measure' might not be a measure as it might take values with both signs. If $\theta_n<\theta_K$ and $\nu_n$ is $\theta_n$-subinvariant, then  $\theta_K\le \theta(v_n)$  \cite{nairPollett} and the average of $\theta_n$ and $\theta(\nu_n)$ is returned. Taking the average ensures not too big jumps. If $\theta_n>\theta_K$ and $\nu_n$ is $\theta_n$-superinvariant  (which is defined similarly to $\theta_n$-subinvariant), then  $\theta_K\ge \theta(v_n)$.  Positivity of measures and $\theta_n$-sub(super)invariance are judged based on finitely many point masses. Note that if $\theta>\theta_K$ ($\theta<\theta_K$), then a $\theta$-subinvariant ($\theta$-superinvariant) cannot exist \cite{nairPollett}.

  Alternatively, one might apply   convex optimisation to find a generator for a specific $\theta$, provided such exists, using large $n$ and an arbitrary convex objective function.  Whether a   generator found in this way is the generator of  a QSD, might subsequently be tested against condition \eqref{eq:model}.   For $\theta>0$ and $n\ge\sA$, let
$$D_n(\theta)=
\Big\{v(J)\in \R^{\delta+1}_{\ge0} \ \Big|\ \textstyle\sum_{j\in J}v(j)R_j(k,\theta )\ge 0, \ k=\sA,\ldots,n,\ \lVert v(J)\rVert_1=1\Big\} 
\subseteq \Delta(\delta),$$
where $\Delta(m)\subseteq\R^{m+1}$ denotes the $m$-simplex.
Furthermore, let $D_\infty(\theta)=\cap_{n=\sA}^\infty D_n(\theta)$.

 \begin{lemma}
The set $D_n(\theta)$ is  closed and convex  for all $n\ge \sA$ and $\theta\in\R$, and  $D_{n+1}(\theta)\subseteq D_n(\theta)$. Furthermore, $D_\infty(\theta_K)\not=\emptyset$   and  $D_\infty(\theta)=\emptyset$ for $\theta>\theta_K$.  If there exists a $\theta$-regular measure $\nu$, then $D_\infty(\theta)\supseteq\{\nu\}$.
\end{lemma}

Similar approaches might be used to compute $\theta$-invariant vectors.
 All computations in the examples below are done in \texttt{R}. Symbolic computation is done with the \texttt{R} package \texttt{caracas} that calls Python's symbolic routines  from \texttt{R}. 
  Symbolic computation is  time consuming     and finding the smallest root of $\rho_n(\theta)$  fails for $n$ larger than $\approx20$, even in 
  examples with few jump vectors.  For $\sigma_n(\theta)$, it is generally worse.

  \subsection{Examples}
 
We discuss a few examples of one-species SRNs with mass-action kinetics.   Throughout the examples, we use \emph{Index $n$} to represent the number of iterations and \emph{State $n$}  when referring to the  states of the Markov chain). The solid blue line in plots indicates a (likely) true $\theta_K$, and the solid red line,  $x=y$, indicates the graph of the identity map of slope one.

\color{black}

\begin{figure}[h]
\begin{center}
\includegraphics[width=4in]{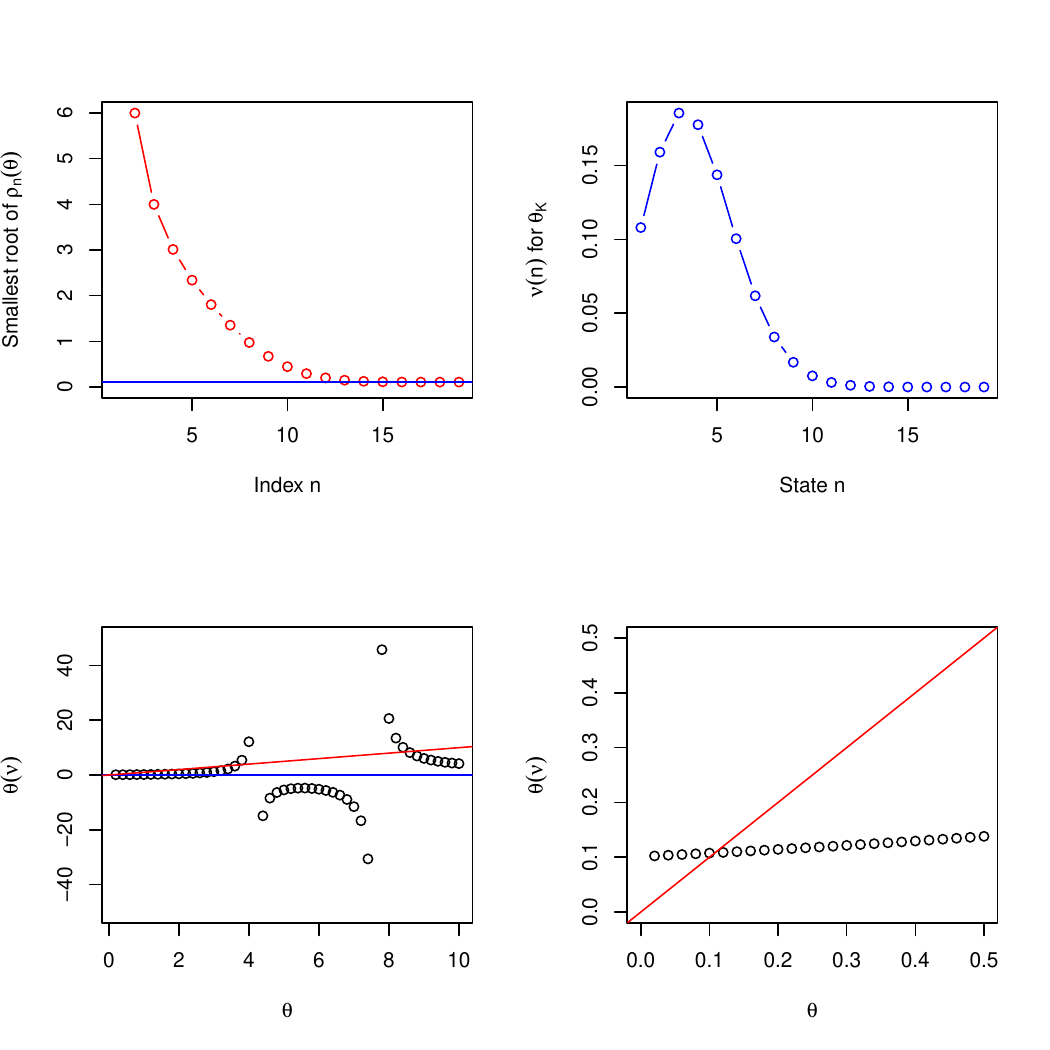}
\caption{Top left:  The smallest root of $\rho_n(\theta)$ for $n=2,\ldots,19$ (red circle), which seems to approach the solid blue horizontal line giving $\theta_K\approx0.1081$. Top right: The extremal QSD for $\theta_K\approx0.1081$ (blue circles).   Bottom left: $\theta(\nu)$ as function of $\theta$. For different values of $\theta$, the corresponding generator (and invariant vector) is determined from which $\theta(\nu)$ is calculated.  The blue line is the true $\theta_K$,  and the red line is the identity function. Bottom right: Blow up of bottom left for small values.}
\label{fig:srn1}
\end{center}
\end{figure}

\begin{example}
Consider the SRN (which furthermore is a BD process) with reactions 
\begin{equation*}
\tS \ce{->[\lambda_1]} 0,\quad \tS\ce{<=>[\lambda_2][\lambda_3]} 2\tS,
\end{equation*}
where $\lambda_1(x)=x$, $\lambda_2(x)=5x$ and $\lambda_3(x)=x(x-1)$, $x\ge1$. According to \cite{HWX}, the SRN has a unique QSD for Kingman's parameter $\theta_K$. Calculating the smallest positive root of $\rho_n(\theta)$ for $n=2,\ldots,19$ yields the approximate value $\theta_K\approx 0.1081$, see Figure \ref{fig:srn1}. The approximate value for $\theta_K$ is confirmed by Algorithm 1. Within the range of $(0,10)$, $\theta=\theta(\nu)$ crosses the graph of the identity function three times.   However, in two cases, $\theta>\theta_K$ and the corresponding $\nu$ must take negative values for some $n$ as there does not exist any $\theta$-invariant measure  for $P$ for $\theta>\theta_K$.  It is likely that this is generic. In other words, even if the model is not a BD process, and $\theta=\theta(\nu)$ has more than one positive zeros, all but one zero are solutions for signed $\theta$-invariant measures. This seems consistent with the observation for the modification of the model (allowing two linearly independent stationary measures for an explosive CTMC.) Numerical computations seem to support that the extremal QSD is $\theta_K$-regular. 
\end{example}

\begin{figure}[h]
\begin{center}
\includegraphics[width=4in]{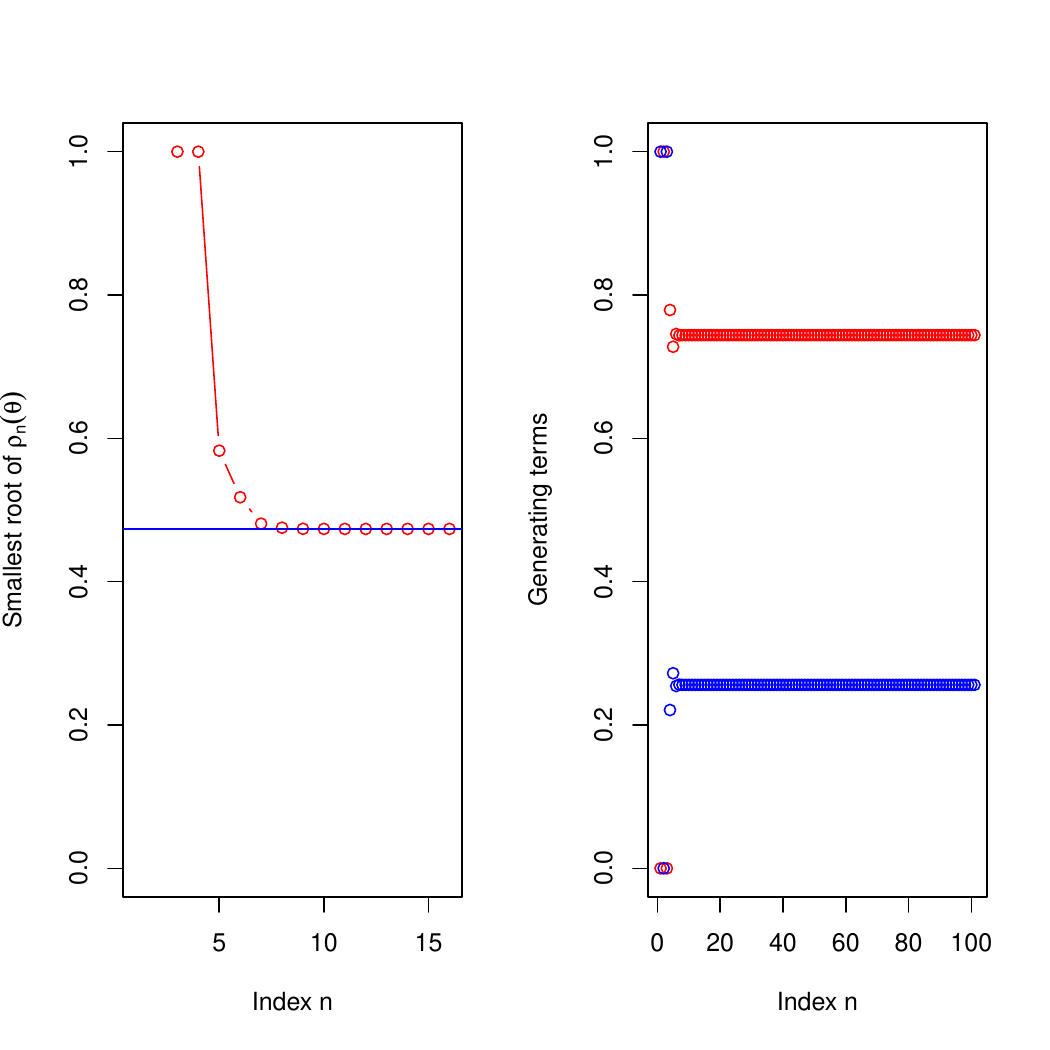}
\caption{Left:  Numerical computation of $\theta_K$ via $\rho_n(\theta)=0$ for $n=2,\ldots,16$. Right: The generating terms. They are  approximately $\nu(1)\approx 0.7440$ and $\nu(2)\approx0.2560$ under one-norm normalisation.
}
\label{fig:srn2}
\end{center}
\end{figure}

\begin{example}
Consider the SRN (which  is not a BD  process) with reactions 
\begin{equation*}
\tS \ce{->[\lambda_1]} 2\tS,\quad 2\tS\ce{->[\lambda_2]} 0,
\end{equation*}
where $\lambda_1(x)=x$ , $\lambda_2(x)=x(x-1)$, $x\ge1$, and $\sD=1$. According to \cite{HWX}, the SRN has a unique QSD for Kingman's parameter $\theta_K$. Calculating the smallest positive root of $\rho_n(\theta)$ for $n=2,\ldots,16$ yields the approximate value $\theta_K\approx 0.4637$, see Figure \ref{fig:srn2}. In this case the roots agree on four decimal points from $n=10$, and  the approximate value for $\theta_K$ is confirmed by the numerical approach described above. The generating terms converge very fast. In the figure, this is shown by calculating the generating terms for $n\le100$. Numerical computations confirm the extremal QSD is $\theta_K$-regular. 
\end{example}

\begin{figure}[h]
\begin{center}
\includegraphics[width=4in]{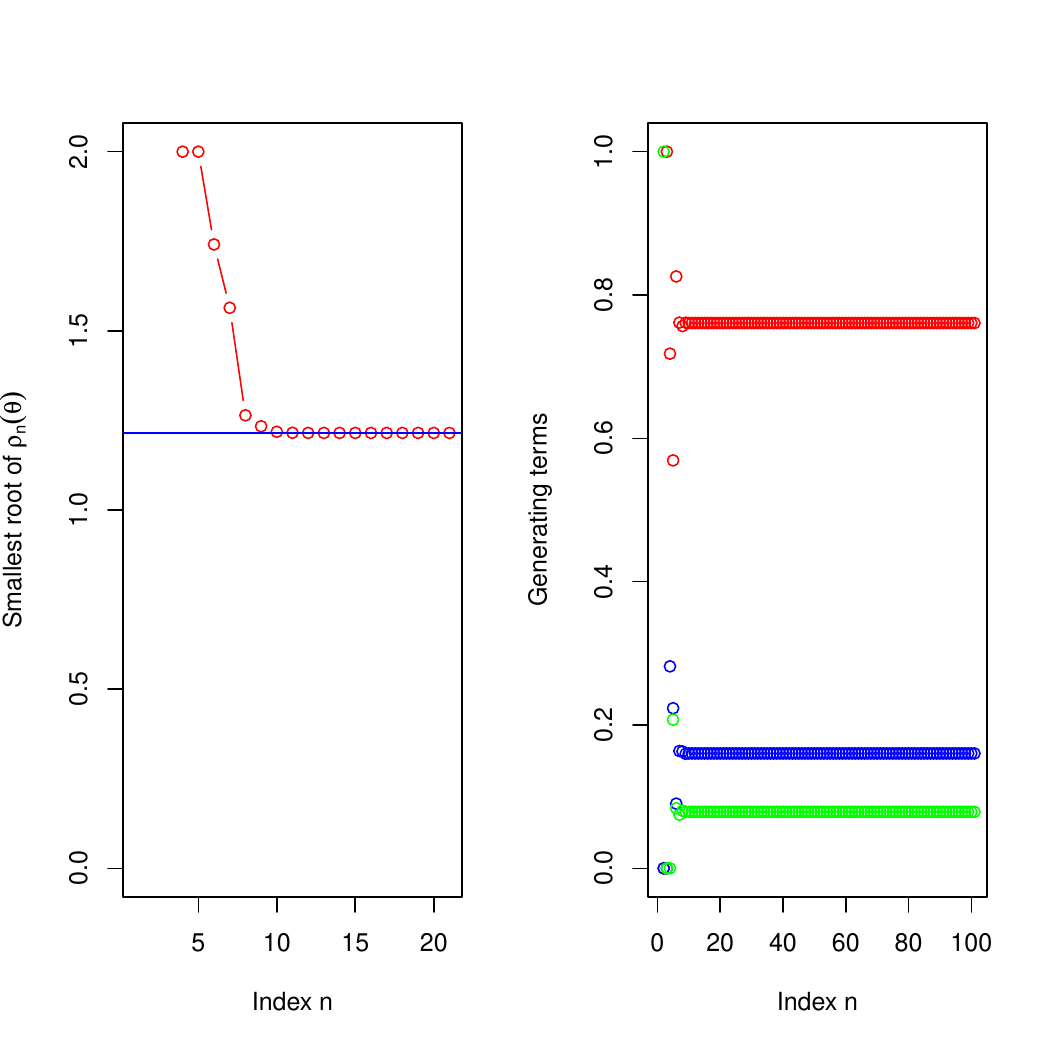}
\caption{Left: The smallest root of $\rho_n(\theta)$ for $n=2,\ldots,21$. Right: The generating terms. They are approximately $\nu(1)\approx 0.7608$, $\nu(2)\approx0.1603$ and $\nu(3)\approx0.0788$, under one-norm normalisation.}
\label{fig:srn3}
\end{center}
\end{figure}

\begin{example}
Consider the SRN (which  is not a BD  process) with reactions 
\begin{equation*}
\tS \ce{->[\lambda_1]} 3\tS,\quad 3\tS\ce{->[\lambda_2]} 0,\quad  \tS\ce{->[\lambda_3]} 0,
\end{equation*}
where $\lambda_1(x)=x$ , $\lambda_2(x)=x(x-1)(x-2)$, $\lambda_3(x)=x$, $x\ge1$, and $\sD=2$. According to \cite{HWX}, the SRN has a unique QSD for Kingman's parameter $\theta_K$. Calculating the smallest positive root of $\rho_n(\theta)$ for $n=2,\ldots,21$ yields the approximate value $\theta_K\approx 1.2150$, see Figure \ref{fig:srn3}. In this case the roots agree on four decimal points from $n=14$, and  the approximate value for $\theta_K$ is confirmed by the numerical approach described above. The generating terms converge very fast. In the figure, this is shown by calculating the generating terms for $n\le100$. Numerical computations confirm the extremal QSD is $\theta_K$-regular.
\end{example}

\begin{figure}[h]
\begin{center}
\includegraphics[width=4in]{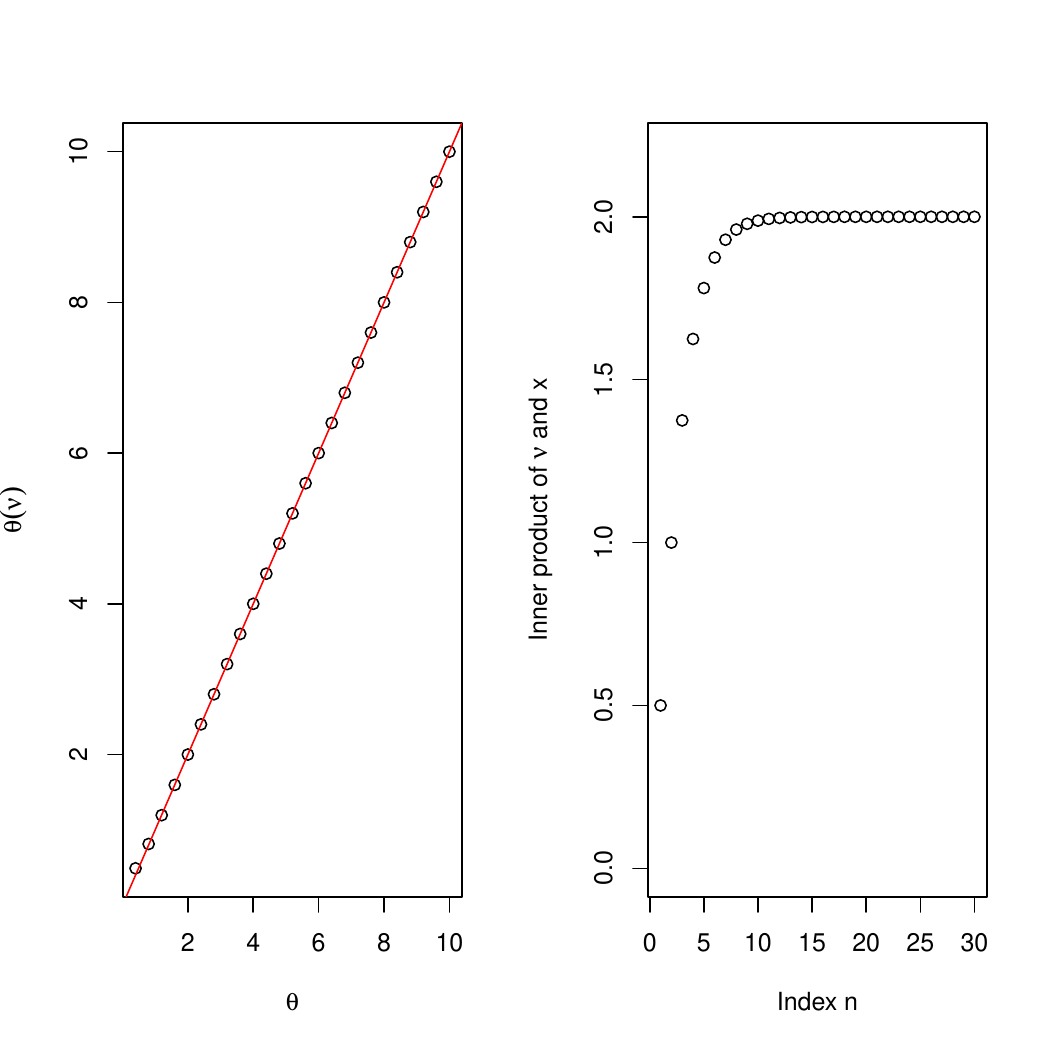}
\caption{Left: $\theta(\nu)$.  Right: The truncated inner product for the extremal QSD $\nu$ and the $1$-invariant vector $x$ for $Q$, calculated  for different   values of $n$, $\sum_{i=1}^n \nu(i)x(i)$.  It seems the product (series) converges to 2.} 
\label{fig:srn4}
\end{center}
\end{figure}

 \begin{example}
Consider a  linear  birth-death process generated by  reactions 
\begin{equation*}
\tS \ce{->[\lambda_1]} 2\tS,\quad \tS\ce{->[\lambda_2]} 0,
\end{equation*}
where $\lambda_1(x)=x$ and $\lambda_2(x)=2x$, $x\ge1$ \cite{MV12}. According to \cite{MV12}, the process has infinitely many QSD. Using the iterative procedure described above yields   Kingman's parameter $\theta_K\approx 1.0000$ (the true value is $1$).   Numerical computations in Figure \ref{fig:srn4} indicate that the condition in Lemma \ref{lem:cond} is fulfilled at least for $\theta\in(0,10)$. Based on $\theta_K=1$, the extremal QSD as well as the $1$-invariant vector for $Q$ is found ($x(n)=n$ for $n\ge1$). Figure \ref{fig:srn4} indicates the extremal QSD is  $1$-regular. This example demonstrates that the truncation approximation proposed in Section~\ref{sec:characK} successfully selects the extremal QSD among the infinitely many QSDs.  
\end{example}

\color{black}

\section*{Acknowledgements}

The work was initiated when the authors were working at the University of Copenhagen.  CW acknowledges support from the Novo Nordisk Foundation (Denmark), grant NNF19OC0058354.  CX acknowledges financial  support from TUM University Foundation and the Alexander von Humboldt Foundation, a start-up funding from the University of Hawai'i at M\={a}noa, a Travel Support for Mathematicians from the Simons Foundation (MP-TSM-00002379), and the standard research grant from the National Science Foundation (DMS 2606466).
\medskip

\noindent\textbf{Disclosure of AI use.} The examples in Appendix \ref{app:extTwo} and \ref{app:twoInv} are generated in part with the help of AI agents. The remaining part of the paper is created entirely by the authors.

 \bibliographystyle{plain} 
 \bibliography{references}

\appendix

 \section{Appendix}
 
 \subsection{Proofs of statements in Sections \ref{sub:QSD} and \ref{sec:trajectory}}
\label{app:proofs}

\begin{proof}[Proof of Theorem \ref{thm:pairs}]
Let $x$ be a  $\theta$-invariant vector. For $i,j\in A^c$, define
$$r_{ij}(t)=\frac{x_j e^{\theta  t}}{x_i}p_{ij}(t),\quad t\ge0.$$
By evaluation,   $(R_t)_{t\ge0}$, $R_t=(r_{ij}(t))_{i,j\in A^c}$ forms a family of stochastic transition matrices on $A^c$ \cite{Kingman63}.  
 The sets  $D_A$, $D_{\to j}$ and $D_{i\to}$ are identical to the corresponding sets  for the original chain, which might be seen from the $q$-matrix of $(R_t)_{t\ge0}$.
Either the corresponding Markov chain is recurrent in which case there is a unique (up to scaling) stationary measure on $A^c$, or the Markov chain is transient in which case there exists a stationary measure on $A^c$, not necessarily unique, using 
$\#D_{\to j}<\infty$ \cite[Corollary]{H57}, \cite{WXnote}.  Choose one such stationary measure, say $\pi$,  and define a measure $\nu$ by $\nu_i=\pi_i/x_i$, $i\in A^c$. By invariance of $\pi$,
\begin{align*}
e^{-\theta  t}\nu_j&=e^{-\theta  t}\frac{\pi_j}{x_j}=e^{-\theta  t}\frac{1}{x_j} \sum_{i\in A^c}\pi_i r_{ij}(t)=e^{-\theta  t}\frac{1}{x_j}\sum_{i\in A^c}\nu_ix_ir_{ij}(t)=\sum_{i\in A^c} \nu_ip_{ij}(t),
\end{align*}
and $\nu$ is $\theta$-invariant non-zero measure for $P$. For the reverse conclusion, we define 
$$r'_{ij}(t)=\frac{\nu_j e^{\theta  t}}{\nu_i}p_{ji}(t),\quad t\ge0$$
(with $i$ and $j$ reversed on the right hand side). By evaluation,   $(R'_t)_{t\ge0}$, $R'_t=(r'_{ij}(t))_{i,j\in A^c}$ forms a family of stochastic transition matrices on $A^c$ \cite{Kingman63}.  Then, define   the positive vector $x$ by $x_i=\pi'_i/\nu_i$, $i\in A^c$, where $\pi'$ is the invariant measure under $(R'_t)_{t\ge0}$ (which exists for the same reasons as $\pi$,  now using $\#D_{i\to}<\infty$ \cite[Corollary]{H57}, \cite{WXnote}), and we have
 \begin{align*}
e^{-\theta  t}x_j&=e^{-\theta  t}\frac{\pi'_j}{\nu_j}=e^{-\theta  t}\frac{1}{\nu_j} \sum_{i\in A^c}\pi'_i r'_{ij}(t)=e^{-\theta  t}\frac{1}{\nu_j}\sum_{i\in A^c}\nu_ix_ir'_{ij}(t)=\sum_{i\in A^c} x_ip_{ji}(t),
\end{align*}
and $x$ is $\theta$-invariant     for $P$.  The last part follows from Lemma \ref{lem:non-exist}.
 \end{proof}

\begin{proof}[Proof of Theorem \ref{cor:2measures}]
A \emph{signed measure} on $A^c$ is said to be $\theta$-subinvariant for $P$ if it fulfils \eqref{eq:Pinv} with $\le$ for some $\theta\in\R$. A signed measure is \emph{proper} if it takes both positive and negative values. We will prove the following from which the statement of the theorem is a consequence:

\begin{itemize}
\item[$(*)$] Let  $\sigma$ be a proper signed $\theta$-subinvariant measure for $P$ for  some $\theta\le\theta_K$. Then, $\#\{i\in A^c| \sigma_i<0\}= \infty$.
\end{itemize}

Proof of lemma:   Since $\mu$ is $\theta'$-invariant, then it is also $\theta$-subinvariant, hence $\sigma=\mu-\nu$ is a $\theta$-subinvariant   prober signed measure on $A^c$. Furthermore, $ \{i\in A^c| \sigma_i<0\}=\{i\in A^c| \nu_i>\mu_i\}$, and the desired conclusion follows   from $(*)$. If $\theta=\theta'$, then  consider $\sigma=\mu-\nu$ and $\tau=\nu-\mu$.
 
Proof of $(*)$:  Assume oppositely  that $M=\#\{i\in A^c| \sigma_i<0\}<\infty$. Let $x$ be a  $\theta_K$-subinvariant vector  with positive entries, which exists according to \cite{Kingman63}. For $i,j\in A^c$, define
$$r_{ij}(t)=\frac{x_j e^{\theta  t}}{x_i}p_{ij}(t)\le\frac{x_j e^{\theta_K  t}}{x_i}p_{ij}(t),\quad t\ge0.$$
From  \cite{Kingman63}, $(R_t)_{t\ge0}$, $R_t=(r_{ij}(t))_{i,j\in A^c}$ forms a family of substochastic transition matrices. Since  $M<\infty$, then $\mu_j=-x_j\sigma_j$, $j\in A^c$, defines a proper signed measure with finite positive part $\mu^+$. Furthermore, by $\theta$-subinvariance, 
$$\mu_j=-x_j\sigma_j\le -x_je^{\theta t} \sum_{i\in A^c} \sigma_i p_{ij}(t)=  -\sum_{i\in A^c}x_i\sigma_i \frac{x_j e^{\theta  t}}{x_i}p_{ij}(t)= \sum_{i\in A^c}\mu_i r_{ij}(t).$$
   Let $J$ be a Jordan set for $\mu$, that is, $\mu(J \cap B)=\mu^+(B)$ for any $B\subseteq A^c$. Then,    
\begin{align}\label{eq:muplus}
\mu^+ R_t(B)&\ge \mu^+ R_t(B\cap J)=\int_{A^c} R_t(i,B\cap J) d\mu^+(i)\ge \int_{A^c} R_t(i,B\cap J) d\mu(i) \nonumber\\
&\ge \mu(B\cap J)= \mu^+(B).
 \end{align}
Moreover, $0<R_t(i,A^c)\le 1$, $i\in A^c$ (strict inequality due to irreducibility of $A^c$), then $\mu^+R_t(A^c)\le \mu^+(A^c)$ holds, which together with finiteness  implies equality in \eqref{eq:muplus} for all $B\subseteq A^c$.  Taking $B=J^c$, the complement of the Jordan set, yields that the left hand side of \eqref{eq:muplus} fulfils $\mu^+ R_t(J^c)>0$, while the right hand side is $\mu^+(J^c)=0$, which is a contradiction. Hence, there cannot be a proper signed $\theta$-subinvariant measure with  $M<\infty$.
\end{proof}

\begin{proof}[Proof of Lemma \ref{lem:seqtn}]
We first prove that $F_{ii}(s,t)\to e^{\theta_K s}$ for $t\to\infty$. Note that
\begin{align*}
F_{ii}(ns,t)&=\frac{\PP_i(\tau_A>t-ns)}{\PP_i(\tau_A>t-(n-1)s)}\frac{\PP_i(\tau_A>t-(n-1)s)}{\PP_i(\tau_A>t-(n-2)s)}\cdots\frac{\PP_i(\tau_A>t-s)}{\PP_i(\tau_A>t)}\\
&=\frac{\PP_i(\tau_A>t-(n-1)s-s)}{\PP_i(\tau_A>t-(n-1)s)}\frac{\PP_i(\tau_A>t-(n-2)s-s)}{\PP_i(\tau_A>t-(n-2)s)}\cdots\frac{\PP_i(\tau_A>t-s)}{\PP_i(\tau_A>t)},
\end{align*}
hence, taking the limit as $t\to\infty$ on both sides,
\begin{align*}
f_{ii}(ns)&= f_{ii}(s)^n.
\end{align*}
Taking $s=1/m$ yields $f_{ii}(n/m)= f_{ii}(1/m)^n=f_{ii}(1)^{n/m}$. Thus, $f_{ii}(1)$ determines $f_{ii}$ on all non-negative rational numbers, which determines the values on all non-negative real numbers as $f_{ii}$ is non-decreasing in $s$ and continuous. Note that $\{\tau_A>t-s\}\supseteq\{\tau_A>t\}$ which implies that $F_{ii}(s,t)\ge1$ and thus $f_{ii}(s)\ge1$ for all $s>0$. Hence, $f_{ii}(s)=e^{\theta_is}$ for some $\theta_i\ge0$. This shows $f_{ii}$ is non-decreasing and continuous in $s$.

  If $D_A$ is finite and  $ \theta_K>0$, then \cite{JR1995,Kingman63}
 $$-\lim_{t\to\infty} \frac{\log(\PP_i(\tau_A>t)) }t = \theta_K,\quad i\in A^c.$$
 For $\epsilon>0$, one might choose $N\in\N$ large enough, such that for $n>N$, we write in terms of a telescoping sum:
      \begin{align*}
     - \log(\PP_i(\tau_A>n))&=- \log(\PP_i(\tau_A>N))+ \sum_{k=N+1}^{n} \Bigl(\log(\PP_i(\tau_A>k-1))-\log(\PP_i(\tau_A>k))\Bigl)\\
    &\le - \log(\PP_i(\tau_A>N))+ (n-N)(\theta_i+\epsilon);
 \end{align*}
 analogously, $-\log\mathbb{P}_i(\tau_A>n)\ge - \log(\PP_i(\tau_A>N))+ (n-N)(\theta_i-\epsilon)$,  and we conclude by division by $n$ and letting $n\to\infty$, that $\theta_i=\theta_K$, independent of $i\in A^c$. Since $\theta_i=\theta_K$ independent of $i\in A^c$, we have $f_{ii}(s)=f_{jj}(s)$; by definition, $f_{ii}(0)=1$.

  We find for $s,u\ge0$, 
    \begin{align*}
   \frac{\PP_j(\tau_A>t-s)}{\PP_i(\tau_A>t-u)}&= \frac{\PP_j(\tau_A>t-s)}{\PP_k(\tau_A>t)}\frac{\PP_k(\tau_A>t)}{\PP_i(\tau_A>t-u)}\,\, \xrightarrow[]{t\to\infty} \,\,  f_{jk}(s )f_{ik}(u)^{-1}.
      \end{align*} 
 Hence $f_{ji}(s-u)=f_{jk}(s)f_{ik}(u)^{-1}$, which implies that $f_{jj}(s)=f_{ji}(s)f_{ij}(0)$ and $f_{ji}(0)=f_{ij}(0)^{-1}$. 
Let $x_{i_0}=1$ for some fixed $i_0\in A^c$, and $x_j/x_{i_0}=f_{ji_0}(0) >0$. Then, 
 $$f_{ji}(s)=\frac{x_j}{x_i}e^{\theta_K s},\quad i,j\in A^c,\quad s\in\R_{\ge0},$$
 and by Markov property as well as the law of total probability, we have
 $$\sum_{j\in A^c}\frac{p_{ij}(s)\PP_j(\tau_A>t -s)}{\PP_i(\tau_A>t )}=1,\quad \text{then}\quad \sum_{j\in A^c}x_jp_{ij}(s)\le e^{-\theta_K s} x_i,$$
 by Fatou's lemma,  the sequence $(x_i)_{i\in A^c}$ is $\theta_K$-subinvariant, and  $\theta_K$-invariant if and only if   $(r_{ij}(t))_{j\in A^c}$ is a probability kernel for every $i\in A^c$. 
   \end{proof}

\begin{proof}[Proof of Proposition \ref{thm:firsttime}]
 Using the Markov property of $(X_t)_{t\ge0}$  yields
  \begin{align}\label{eq:conddens}
\PP_{i_0}(X_{t_1}=i_1,\ldots,X_{t_k}=i_k \ |\ \tau_A>t)& =\PP_{i_0}(X_{t_1}=i_1,\ldots,X_{t_k}=i_k) 
 \frac{\PP_{i_k}(\tau_A>t-t_k)}{\PP_{i_0}(\tau_A>t)}, 
    \end{align} 
  where the left hand side defines the marginal distributions of the conditional  process   with fixed initial condition.  
   We will show that the conditional  process  converges weakly to $(Z_s)_{s\ge0}$ as $t\to\infty$. It follows from Lemma \ref{lem:seqtn} that the marginal distributions converge to the right limit, and $\theta_K$-invariance of $x$ guarantees the limit is a probability distribution (Lemma \ref{lem:seqtn}).
   
To show tightness, we  verify Aldous' condition \cite[Thm 16]{Pollard}:  For all $s>0$, $\eta>0$, $\epsilon>0$, there exist  $\delta>0$ and $T>0$, such that
\begin{align}\label{eq:aldous}
\PP_{i}(\|X_{\tau+u}-X_{\tau}\|\ge \eta\ |\ \tau_A>t)\le\epsilon,\quad\text{for}\quad t>T,\quad 0< u\le \delta,
\end{align}
where $\tau$ is any stopping time with respect to the filtration of the conditional process, and $\tau\in[0,s]$. Such a stopping time is also a stopping time for the unconditional process.
 
Assume $s>0$, $\eta>0$, $\epsilon'>0$ are given.  Let $M_{\epsilon'}\subseteq A^c$ be such that 
$$ \PP_i(\exists t\in[0,s+1]\colon X_t\not\in M_{\epsilon'})\le \epsilon',\quad\text{which implies}\quad \PP_i(X_\tau\not\in M_{\epsilon'})\le  \epsilon',$$
for an arbitrary stopping time $\tau\in[0,s]$. Such a set $M_{\epsilon'}$ can be found because the Markov chain is absorbing with certainty.
  We first choose $\delta$. Consider the   probability:
\begin{align*}
\PP_{i}(\|X_{\tau+u}-X_{\tau}\|\ge \eta)&\le \PP_{i}( X_{\tau+u}\not=X_{\tau} ,X_\tau\in M_{\epsilon'})+\epsilon'\\
&=\sum_{j\in M_{\epsilon'}} \PP_{i}( X_{\tau+u}\not=j| X_{\tau}=j )\PP_i(X_{\tau}=j)+\epsilon'\\
&=\sum_{j\in M_{\epsilon'}} \PP_{j}( X_u\not=j )\PP_i(X_{\tau}=j)+\epsilon'\\
&\le uq_{\epsilon'} \PP_i(X_{\tau}\in M_{\epsilon'}) +\epsilon'\le uq_{\epsilon'}   +\epsilon'\le 2\epsilon',
\end{align*}
where $q_{\epsilon'}\ge \max(-q_{ii}|i\in M_{\epsilon'})$ is a constant independent of $u$ as long as $u$ is small enough, that is, there is $\delta_{\epsilon'}$, such that the inequality holds for $0<u\le \delta_{\epsilon'}$ \cite[\textsection1.2]{A91}.   

Assume $s>0$, $\eta>0$, $\epsilon>0$ are given. We will later relate $\epsilon$ to $\epsilon'$. Choose a finite set $K_\epsilon\subseteq A^c$, using \eqref{eq:conddens} and that the limit is a probability measure, such that
\begin{align*}
\sum_{j\in K_\epsilon^c}\PP_{i}(X_{s+1}=j )  \frac{x_j}{x_i}e^{\theta_K(s+1)} &\le  \epsilon,
\end{align*}
and subsequently, choose $T_\epsilon>0$, such that
 \begin{align*}
\Big|\PP_{i}(X_{s+1}=j )  \frac{x_j}{x_i}e^{\theta_K(s+1)} - \PP_{i}( X_{s+1}=j \ |\ \tau_A>t)\Big|& \le  \frac{\epsilon}{K_\epsilon},
\end{align*}
for $j\in K_\epsilon$ and all $t>T_\epsilon$. It follows from the triangular inequality that
$$\sum_{j\in K_\epsilon^c} \PP_{i}( X_{s+1}=j \ |\ \tau_A>t) \le 2\epsilon, $$ 
for all $t>T_\epsilon$. We have
\begin{align*}
&\hspace{-2cm}\PP_{i}(\|X_{\tau+u}-X_{\tau}\|\ge \eta\ |\ \tau_A>t) =\sum_{j\in A^c}\PP_{i}(\|X_{\tau+u}-X_{\tau}\|\ge \eta, X_{s+1}=j\ |\ \tau_A>t)\\
&\le \sum_{j\in K_\epsilon}\PP_{i}(\|X_{\tau+u}-X_{\tau}\|\ge \eta, X_{s+1}=j\ |\ \tau_A>t)+2\epsilon\\
&=\sum_{j\in K_\epsilon}\PP_{i}(\|X_{\tau+u}-X_{\tau}\|\ge \eta, X_{s+1}=j) \frac{\PP_{j}(\tau_A>t-(s+1))}{\PP_{i }(\tau_A>t)}+2\epsilon \\
&\le \sum_{j\in K_\epsilon}\PP_{i}(\|X_{\tau+u}-X_{\tau}\|\ge \eta, X_{s+1}=j)  \frac{x_j}{x_i}e^{\theta_K({s+1})}+3\epsilon \\
&\le  \PP_{i}(\|X_{\tau+u}-X_{\tau}\|\ge \eta )  \frac{\max(x_k|k\in K_\epsilon)}{x_i}e^{\theta_K({s+1})}+3\epsilon \\
&\le 2\epsilon' \frac{\max(x_k|k\in K_\epsilon)}{x_i}e^{\theta_K({s+1})}+3\epsilon=4\epsilon.
\end{align*}
In the fourth line potentially by making $T_\epsilon$ larger. In the last line by choosing $\epsilon'$ appropriately. Hence, we have shown Aldous' condition \eqref{eq:aldous}, hence weak convergence.

For the second part, stationarity of $\pi$ follows from 
 \begin{align*}
\pi_j&=\nu_jx_j=e^{\theta_K  t}x_j \sum_{i\in A^c}\nu_i p_{ij}(t)= \sum_{i\in A^c}\nu_ix_i r_{ij}(t)=\sum_{i\in A^c}\pi_i r_{ij}(t),\end{align*}  
where $r_{ij}(t)$ is as in Lemma \ref{lem:seqtn}. The proof is completed.
 \end{proof}

 \subsection{An example with two independent infinite $\theta$-invariant measures for $P$} 
\label{app:extTwo}
  
We construct an example of  a CTMC  $(X_t)_{t\geq0}$ on a countable
state space, such that the process  conditional on non-extinction has two infinite $\theta$-invariant measures for $\theta=2$.

\begin{theorem}
\label{thm:main-counterexample}
There exists a continuous-time Markov chain on $\mathbb{N}_0$ with the following properties:
\begin{enumerate}[label=\textup{(\roman*)}]
\item it has the single absorbing state $0$;
\item its remaining states in $\N$ form one irreducible open
communicating class;
\item every jump has magnitude at most two;
\item for the same value $\theta=2$, the killed chain has two linearly
independent positive $\theta$-invariant measures;
\item after normalization by $\nu_1(x)=1$, the complete family of positive
$2$-invariant measures is a cone with exactly two extremal rays,  $\nu(2)$ and $\nu(4)$:
\[
\{\nu(x):x\in[2,4]\}.
\]
\end{enumerate}
\end{theorem}

Below we will give the concrete construction in two steps. (1) Construct a CTMC on $\mathbb{Z}\cup\partial$ with an absorbing state $\partial$ and an open class $\mathbb{Z}$. (2) Construct a CTMC on $\mathbb{N}_0$ with $0$ being the absorbing state and $\mathbb{N}$ the unique open class via a bijection.

\medskip
\noindent\textbf{Step 1.} We begin with an asymmetric simple random walk on $\mathbb{Z}$ with transition rates
\begin{equation*}
q_{z,z+1}=6,
\quad
q_{z,z-1}=1,
\qquad z\in\Z,
\end{equation*}
Then we adjoin an absorbing state $\partial$ to $\Z$ with killing at the origin to construct the CTMC on $\mathbb{Z}\cup\partial$
\begin{equation*}
q_{0,\partial}=1.
\end{equation*}
All other transition rates from $j\in\mathbb{Z}\setminus\{0\}$ to $\partial$ are zero. The CTMC is non-explosive \cite{HWX} and the open class $\mathbb{Z}$ is transient.

We seek positive   measures $m=(m_z)_{z\in\Z}$ satisfying
\begin{equation*}
mQ^{\Z}=-2m,
\end{equation*}
that is, $2$-invariant measures, where superscript $\Z$ indicates the chain jumps on $\Z$. Written out, we have
after simplification,
\begin{align}
m_{z+1}-5m_z+6m_{z-1} &=0,\quad z\neq0,  \nonumber  \\ 
m_{1}-6m_0+6m_{-1}&=0,\quad z=0. \label{eq:bulk-recurrence2}
\end{align}
The characteristic polynomial of \eqref{eq:bulk-recurrence2} is
\begin{equation}
p(r)=r^2-5r+6=(r-2)(r-3).
\label{eq:characteristic}
\end{equation}
Normalize $m_0=1,$ and set $x:=m_1.$

\begin{lemma}
\label{lem:right-solution}
For $x\in\mathbb R$, the unique sequence satisfying
\eqref{eq:bulk-recurrence2} for $z=1,2,\dots$ together with
$m_0(x)=1$ and $m_1(x)=x$ is
\begin{equation}
m_n(x)=(3-x)2^n+(x-2)3^n,
\qquad n\geq0.
\label{eq:right-formula}
\end{equation}
\end{lemma}

\begin{proof}
By \eqref{eq:characteristic}, every solution of the second-order recurrence equation on the right half-line has the form $m_n=A2^n+B3^n.$
The initial conditions give $A+B=1,$ $2A+3B=x.$  Solving yields $A=3-x,$ $B=x-2,$
which proves \eqref{eq:right-formula}.  Uniqueness also follows directly
from the fact that the second-order recurrence equation is determined by
$m_0$ and $m_1$.
\end{proof}

Condition \eqref{eq:bulk-recurrence2} and the normalization
$m_0=1$ give  $m_{-1}=\frac{6-x}{6}.$ Analogously, we have the unique representation of $m_k$ for $k<0$.

\begin{lemma}
\label{lem:left-solution}
For $x\in\mathbb R$, the unique sequence satisfying
\eqref{eq:bulk-recurrence2} for $z=-1,-2,\dots$, together with
$m_0=1$ and   $m_{-1}=\frac{6-x}{6}$, is
\begin{equation}
m_{-k}(x)=(x-3)3^{-k}+(4-x)2^{-k},
\qquad k\geq0.
\label{eq:left-formula}
\end{equation}
\end{lemma}

\begin{proof}
Write $u_k:=m_{-k}$ for $k\geq0$.  Replacing $z$ by $-k$ in
\eqref{eq:bulk-recurrence2} gives
\[
6u_{k+1}-5u_k+u_{k-1}=0.
\]
Its characteristic equation is
\[
6\rho^2-5\rho+1
=
(2\rho-1)(3\rho-1)=0,
\]
with roots $\rho=1/2$ and $\rho=1/3$.  Thus, $u_k=C3^{-k}+D2^{-k}.$
The conditions $u_0=m_0=1$ and
$u_1=m_{-1}=(6-x)/6$ yield
\[
C+D=1,
\qquad
\frac{C}{3}+\frac{D}{2}=\frac{6-x}{6},
\]
which further implies that $C=x-3,$  $D=4-x.$ This is precisely \eqref{eq:left-formula}.
\end{proof}

The next proposition is the key point: the matching parameter $x$ is not
forced to be a single value.  Instead, a whole interval gives strictly
positive measures.

\begin{proposition}
\label{prop:positivity}
\begin{itemize}
    \item[(i)] For the sequence in \eqref{eq:right-formula}, $m_n(x)>0$  for all  $n\geq0$
if and only if $x\geq2$.
    \item[(ii)]
For the sequence in \eqref{eq:left-formula}, $m_{-k}(x)>0$ for all $k\geq0$
 if and only if $x\leq4$.
\end{itemize}
\end{proposition}
\begin{proof}
\noindent(i) Suppose first that $2\leq x\leq3$.  Then, $3-x\geq0,$ $x-2\geq0,$
and the two coefficients in \eqref{eq:right-formula} are nonnegative.
Since their sum is one, they are not both zero, so
$m_n(x)>0$ for all $n\geq0$.

Now suppose that $x\geq3$.  Rewrite \eqref{eq:right-formula} as
\begin{align*}
m_n(x)
&=
-(x-3)2^n+\bigl(1+(x-3)\bigr)3^n=3^n+(x-3)(3^n-2^n).
\end{align*}
Both terms on the last line are nonnegative, and the first is strictly
positive.  Hence $m_n(x)>0$ for all $n\geq0$.

Conversely, suppose that $x<2$.  Then, the coefficient $x-2$ of the
dominant exponential $3^n$ is negative.  More explicitly,
\[
\frac{m_n(x)}{3^n}
=
(3-x)\left(\frac23\right)^n+(x-2)
\longrightarrow x-2<0,
\]
as $n\to\infty$.
Therefore $m_n(x)<0$ for all sufficiently large $n$.  Positivity on
the entire right half-line is impossible.

\noindent(ii). Suppose first that $3\leq x\leq4$.  Then, $x-3\geq0,$ $4-x\geq0,$ 
and the two coefficients in \eqref{eq:left-formula} are nonnegative and
sum to one.  Hence $m_{-k}(x)>0$ for every $k\geq0$.

If $x\leq3$, write
\begin{align*}
m_{-k}(x)&=-(3-x)3^{-k}+\bigl(1+(3-x)\bigr)2^{-k}=2^{-k}+(3-x)(2^{-k}-3^{-k}).
\end{align*}
Since $2^{-k}\geq3^{-k}$ for $k\geq0$, the second term is nonnegative,
and the first term is strictly positive.  Thus positivity holds for all
$x\leq3$.

Conversely, if $x>4$, then the coefficient $4-x$ of the
slower-decaying term $2^{-k}$ is negative.  Indeed,
\[
\frac{m_{-k}(x)}{2^{-k}}
=
(x-3)\left(\frac23\right)^k+(4-x)
\longrightarrow 4-x<0,
\]
as $k\to\infty$.
It follows that $m_{-k}(x)<0$ for all sufficiently large $k$.
\end{proof}

\begin{theorem}
\label{thm:classification-Z}
Let $m=(m_z)_{z\in\Z}$ satisfy
\[
mQ^{\Z}=-2m,
\qquad
m_0=1.
\]
Then $m_z>0$ for every $z\in\Z$ if and only if there exists
$x\in[2,4]$ such that
\begin{align*}
m_n
&=
(3-x)2^n+(x-2)3^n,
&& n\geq0;&&
m_{-k}=
(x-3)3^{-k}+(4-x)2^{-k},
&& k\geq0.
\end{align*}
Consequently, the set of positive solutions normalized by $m_0=1$ is given by
\[
\{m(x):2\leq x\leq4\}.
\]
\end{theorem}

\begin{proof}
Lemmas~\ref{lem:right-solution} and \ref{lem:left-solution} show that
every normalized solution is uniquely determined by $x=m_1$ and has
the displayed form.  Proposition~\ref{prop:positivity} show that positivity on both half-lines is equivalent to $x\geq2$ and $x\leq4.$
Thus, $x\in[2,4]$, and every value in this interval indeed gives a strictly positive solution.
\end{proof}

\begin{proposition}
\label{prop:decomposition}
For  $x\in[2,4]$,
\begin{equation}
m(x)=\frac{4-x}{2}\,m(2)+\frac{x-2}{2}\,m(4).
\label{eq:convex-decomposition}
\end{equation}
More generally, every nonzero nonnegative solution of
$mQ^{\Z}=-2m$ is of the form
\begin{equation}
a\,m(2)+b\,m(4)
\qquad\text{for unique }a,b\geq0
\text{ with }a+b>0.
\label{eq:cone-decomposition}
\end{equation}
Hence, the set of positive normalized solutions is a nontrivial line segment.
\end{proposition}

\begin{proof}
The coefficients in \eqref{eq:convex-decomposition} are nonnegative and
sum to one.  Both sides solve the same linear   equation.
They also have the same values at $0$ and $1$:
$\frac{4-x}{2}\cdot1+\frac{x-2}{2}\cdot1=1,$ and $\frac{4-x}{2}\cdot2+\frac{x-2}{2}\cdot4=x.$
By uniqueness of the second-order recurrence on both sides of the
origin, together with the matching equation, the two measures coincide.
 
Now let $m$ be a nonzero nonnegative solution.  Irreducibility of the
open class and the   measure equations imply that $m_z>0$ for all $z$: if one coordinate vanished, its equation would force all
coordinates with an incoming transition to vanish, and iteration would force $m\equiv0$.  Thus $c:=m_0>0$.  The normalized measure $\widehat m=m/c$ belongs to the family in Theorem~\ref{thm:classification-Z}, so
\[
\widehat m=\frac{4-x}{2}\widehat m(2)+\frac{x-2}{2}\widehat m(4)
\]
for some $x\in[2,4]$.  Multiplication by $c$ gives
\eqref{eq:cone-decomposition}.  Uniqueness follows from the linear
independence of $m(2)$ and $m(4)$.
\end{proof}

\begin{corollary}
The cone of nonnegative solutions of
\[
mQ^{\Z}=-2m
\]
has exactly two extremal rays, generated by $m(2)$ and $m(4)$.
\end{corollary}

\begin{proof}
Proposition~\ref{prop:decomposition} identifies the cone with the
two-dimensional simplicial cone
\[
\{a\,m(2)+b\,m(4):a,b\geq0\}.
\]
Its only extremal rays are the two coordinate rays.
\end{proof}

\noindent\textbf{Step 2.} We now transfer the construction to the state space $\N_0$.  Define a bijection $\phi:\Z\to\N$ by
\begin{equation*}
\phi(0)=1,
\quad
\phi(k)=2k,\quad k\geq1,
\quad
\phi(-k)=2k+1,\quad k\geq1.
\end{equation*}
Thus, the positive integers on the right half-line of $\Z$ are mapped to
the even states, while the negative integers are mapped to the odd
states. We map the absorbing state $\partial$ to $0$. As the original chain is non-explosive then so is the transferred chain.

Let $Q$ be the full generator on $\N_0$ and let $Q^{\N}$ be its
restriction to the killed chain on $\N$.  Then, $\N$ is an open irreducible communicating class.

For $x\in[2,4]$, define $\nu(x)$ on $\N$ by   $\nu_{\phi(z)}(x):=m_z(x).$
Explicitly,
\begin{align*}
\nu_1(x)=1,\quad \nu_{2k}(x)= (3-x)2^k+(x-2)3^k,\quad\nu_{2k+1}(x)=(x-3)3^{-k}+(4-x)2^{-k},\quad k\geq1.
\end{align*}

\begin{proposition}
For  $x\in[2,4]$, we have $\nu(x)Q^{\N}=-2\nu(x)$, coordinate-wise.
\end{proposition}

\begin{proof}
Since $\phi$ is a bijection, $m(x)Q^{\Z}=-2m(x),$ transporting the identity by $\phi$ gives $\nu(x)Q^{\N}=-2\nu(x).$
\end{proof}

$\theta$-invariance for $Q$  is generally insufficient  to conclude $\theta$-invariance for $P$.  Here, bounded rates
make the semigroup verification elementary.
 
\begin{theorem}[\cite{A91}]
For  $x\in[2,4]$ and  $t\geq0$,
$\nu(x)P_t^{\N}=e^{-2t}\nu(x).$
Thus, $\nu(x)$ is a positive $2$-invariant measure for $P^\N$.
\end{theorem}

 \subsection{Example with two independent $\theta$-invariant measures for $Q$} 
\label{app:twoInv}

We give an example of an SRN for which the cone of $\theta$-invariant measures for $Q$ is two-dimensional. However, the measures are not finite. The Markov chain has positive probability of absorption, but not certain absorption, and the chain might drift off towards infinity.

For a fixed $M>0$,  consider the SRN
\begin{equation}
S \xrightarrow{1} 2S,
\qquad
S \xrightarrow{1} \varnothing,
\qquad
3S \xrightarrow{2M} 5S,
\qquad
3S \xrightarrow{M} S,
\label{eq:cubic-network}
\end{equation}
with reaction rates
$$\lambda_1(n)=n,\quad\lambda_{-1}(n)=n,\quad\lambda_2(n)=2M(n)_3,\quad \lambda_{-2}(n)=M(n)_3,$$
where $(x)_3=x(x-1)(x-2)$. The state $0$ is absorbing, and $\N$ is one irreducible open communicating class. Furthermore, $\alpha=\beta=1$  and $\delta=1$, such that there are two generating terms, $\nu(1), \nu(2)$.
Lemma \eqref{pro-2} gives
\begin{align}
M(n+2)_3\nu(n+2)=&-(n+1)\nu(n+1)+\left(2n+3M(n)_3-\theta\right)\nu(n)\nonumber \\
&\quad -(n-1)\nu(n-1)-2M(n-2)_3\nu(n-2),
\quad n\geq1,
\label{eq:cubic-coordinate-recurrence}
\end{align}
with $\nu(1)=1$ and $\nu(2)=x$ for some $x\in\R$ by normalization. Let $\theta=\tfrac12$ and
\begin{equation*}
W_n:=M(n)_3\nu(n),\quad n\ge1,
\end{equation*}
then $W_1=W_2=0$ and by substitution  
\begin{align}
  W_3&=\frac32-2x,\quad W_4=\frac72x-1-\frac{W_3}{2M}, \quad W_5=\frac92-8x+\frac{11}{12}\frac{W_3}M-\frac{W_4}{6M},\nonumber \\
W_{n+2}&= 3W_n-2W_{n-2}
\notag\\
&\quad
-\frac1M\left[
\frac{W_{n+1}}{n(n-1)}
+\left(\frac1{2n}-2\right)\frac{W_n}{(n-1)(n-2)}
+\frac{W_{n-1}}{(n-2)(n-3)}
\right], \quad n\ge 4.
\label{eq:cubic-perturbed-recurrence}
\end{align}
Letting $M\to\infty$, the limits $\widehat W_n$ of $W_n$, $n\ge 1$, in
\eqref{eq:cubic-perturbed-recurrence} exist inductively, and fulfil
\begin{align*}
 \widehat W_1=\widehat W_2=0,\quad \widehat W_3&=\frac32-2x, \quad\widehat W_4=\frac72x-1,\quad \widehat W_5  =\frac92-8x,\\
 \widehat W_{n+2}&=3\widehat W_n-2\widehat W_{n-2},\quad n\ge4.
\end{align*}
For the odd subsequence $u_k:= \widehat W_{2k+3},$ $ k\geq0,$ we obtain
\[u_{k+1}-3u_k+2u_{k-1}=0,\quad u_0=\frac32-2x,\quad u_1=\frac92-8x.\]
Therefore,
\begin{equation*}
u_k=u_0+(u_1-u_0)(2^k-1)=\left(\frac32-2x\right)+(3-6x)(2^k-1).
\end{equation*}
For the even subsequence $v_k:= \widehat W_{2k+4},$ $ k\geq0,$ we have $v_1=3v_0$, and hence
\begin{equation}
v_k=\left(\frac72x-1\right)(2^{k+1}-1).
\label{eq:cubic-even-solution}
\end{equation}
It follows immediately that $\widehat W_n >0$ for   $n\geq3$, whenever
\begin{equation*}
\frac27<x<\frac12.
\end{equation*}
Indeed, $x>2/7$ makes the coefficient in
\eqref{eq:cubic-even-solution} positive, while $x<1/2$ makes
$u_k>0$, $k\ge0$.

\newcommand{\Wh}{\widehat W}

\begin{proposition}
Fix \(x\in(2/7,1/2)\) and \(M\ge1\). 
There is a finite constant \(C\), depending on $x$, but independent of \(M\) and \(n\), such that
\[
 |W_n-\Wh_n|\le \frac{C}M(\sqrt2)^n,
 \qquad M\ge1,\ n\ge3.
\]
Consequently, there is a finite \(M_0\), depending on $x$, such that
\[
 M>M_0\quad\Longrightarrow\quad W_n>0
 \quad\hbox{for every }n\ge3.
\]
\end{proposition}

\begin{proof}
Write
\[
 \varepsilon=M^{-1},\qquad r=\sqrt2,\qquad
 h=\frac32-2x,\quad b=\frac72x-1,\quad c=3-6x.
\]
All three numbers \(h,b,c\) are positive.

\medskip
\noindent\textbf{1. The limiting sequence.}
From before, rephrased in terms of $h, b, c$,
\[
 \Wh_{2k+3}=c2^k+h-c,\qquad
 \Wh_{2k+4}=b(2^{k+1}-1),\qquad k\ge0.
\]
 Hence
\[
 \frac{\Wh_{2k+3}}{r^{2k+3}}
 =\frac{c+(h-c)2^{-k}}{r^3},\qquad
 \frac{\Wh_{2k+4}}{r^{2k+4}}
 =\frac{b(2-2^{-k})}{4}.
\]
It follows that
\begin{equation}\label{lower}
 \Wh_n\ge ar^n,\quad n\ge3,\qquad
 a=\min\left\{\frac{\min(h,c)}{r^3},\frac b4\right\}>0.
\end{equation}

\medskip
\noindent\textbf{2. A normalized matrix recurrence.}
For \(n\ge4\), define
\[
 X_n=(W_{n+1},W_n,W_{n-1},W_{n-2})^{\mathsf T},
\]
or equivalently,
\[
 X_{n+1}=(T+\varepsilon R_n)X_n,\qquad
 T=\begin{pmatrix}
 0&3&0&-2\\1&0&0&0\\0&1&0&0\\0&0&1&0
 \end{pmatrix},
\]
where the only nonzero row of \(R_n\) is its first row,
\[
 \left(
 -\frac1{n(n-1)},\
 \frac{2-1/(2n)}{(n-1)(n-2)},\
 -\frac1{(n-2)(n-3)},\
 0
 \right).
\]
The characteristic polynomial of \(T\) is
\[
 \lambda^4-3\lambda^2+2=(\lambda^2-2)(\lambda^2-1).
\]
Thus \(T=SDS^{-1}\), where
\[
 D=\operatorname{diag}(r,-r,1,-1).
\]
One concrete choice of \(S\) has columns
\((\lambda^3,\lambda^2,\lambda,1)^{\mathsf T}\), with
\(\lambda=r,-r,1,-1\), in that order. Its columns are linear independent because the eigenvalues are distinct.

Use the vector norm \(\|v\|_*=\|S^{-1}v\|_\infty\) and its induced matrix norm. Put
\[
 A=r^{-1}T,\qquad B_n=r^{-1}R_n,\qquad
 Y_n=r^{-n}X_n,\qquad \widehat Y_n=r^{-n}\widehat X_n,
\]
where \(\widehat X_n\) is defined from \(\Wh_n\) in the same way as \(X_n\).
Then
\begin{equation}\label{normalized}
 Y_{n+1}=(A+\varepsilon B_n)Y_n,\qquad
 \widehat Y_{n+1}=A\widehat Y_n,\qquad \|A\|_*=1.
\end{equation}
Moreover,
\begin{equation*}
 L:=\sum_{n=4}^{\infty}\|B_n\|_*<\infty.
\end{equation*}
To verify this explicitly, put
\(\kappa=\|S^{-1}\|_\infty\|S\|_\infty\). Since
\(\|R_n\|_*\le\kappa\|R_n\|_\infty\), telescoping gives
\[
 L\le\frac{\kappa}{r}\sum_{n=4}^{\infty}
 \left(\frac1{n(n-1)}
 +\frac2{(n-1)(n-2)}
 +\frac1{(n-2)(n-3)}\right)
 =\frac{7\kappa}{3r}.
\]

\medskip
\noindent\textbf{3. Initial bounds.}
The initial values give
\[
 W_4-\Wh_4=-\frac{\varepsilon h}{2},\qquad
 W_5-\Wh_5
 =\varepsilon\left(\frac{11h}{12}-\frac b6\right)
   +\frac{\varepsilon^2h}{12}.
\]
Because \(0<\varepsilon\le1\), we have
\[
 |W_5-\Wh_5|\le\varepsilon(h+b/6).
\]
Consequently, with the constants
\[
 K_1=r^{-4}\|S^{-1}\|_\infty
       \max\{h/2,h+b/6\},\qquad
 K_0=\|\widehat Y_4\|_*+K_1,
\]
we obtain
\begin{equation}\label{initial}
 \|Y_4-\widehat Y_4\|_*\le K_1\varepsilon,\qquad
 \|Y_4\|_*\le K_0.
\end{equation}
These constants depend on \(x\), but not on \(\varepsilon\).

\medskip
\noindent\textbf{4. A bound for the perturbed solution.}
From \eqref{normalized},
\[
 \|Y_{n+1}\|_*
 \le(1+\varepsilon\|B_n\|_*)\|Y_n\|_*.
\]
Induction, followed by \(1+t\le e^t\) for \(t\ge0\), gives
\begin{equation}\label{Ybound}
 \|Y_n\|_*
 \le K_0\prod_{j=4}^{n-1}(1+\varepsilon\|B_j\|_*)
 \le K_0e^{\varepsilon L}\le K_0e^L,
 \qquad n\ge4.
\end{equation}
At \(n=4\), by convention the product is interpreted as \(1\).

\medskip
\noindent\textbf{5. The uniform error estimate.}
Let \(Z_n=Y_n-\widehat Y_n\). Subtraction in \eqref{normalized} yields
\[
 Z_{n+1}=AZ_n+\varepsilon B_nY_n.
\]
Since \(\|A\|_*=1\), iteration and \eqref{initial}--\eqref{Ybound} imply
\[
 \begin{aligned}
 \|Z_n\|_*
 &\le\|Z_4\|_*+
       \varepsilon\sum_{j=4}^{n-1}\|B_j\|_*\|Y_j\|_*\le\varepsilon(K_1+LK_0e^L),\qquad n\ge4.
 \end{aligned}
\]
The second coordinate of \(Z_n\) equals \(r^{-n}(W_n-\Wh_n)\).
Also \(\|v\|_\infty\le\|S\|_\infty\|v\|_*\). Therefore, setting
\[
 C=\|S\|_\infty(K_1+LK_0e^L),
\]
we conclude that
\[
 |W_n-\Wh_n|\le \varepsilon Cr^n\qquad(n\ge4).
\]
The same inequality holds at \(n=3\), since \(W_3=\Wh_3\).
This proves the uniform bound.

\medskip
\noindent\textbf{6. Positivity.}
Combining the error estimate with \eqref{lower}, we obtain
\[
 W_n\ge r^n\left(a-\frac{C }M\right),\qquad n\ge3.
\]
Thus the finite threshold
\[
 M_0=\max\{1,C/a\}
\]
has the stated property. The initial values remain \(W_1=W_2=0\).
\end{proof}

\begin{corollary}
Fix $M_0>0$ and let $M=M_0$ in \eqref{eq:cubic-network}. Then, there exists a closed interval (potentially empty)  $I_{M_0}\subseteq(\tfrac27,\tfrac12)$, such that 
$\nu_x$, $x\in I_{M_0}$, defined recursively by  \eqref{eq:cubic-coordinate-recurrence} and $\nu_x(1)=1$, $\nu_x(2)=x$ with $\theta=\tfrac 12$, is a $\tfrac12$-invariant measure for $Q$ with infinite support. Furthermore, there exists $M_0>0$ for which $I_{M_0}\not=\emptyset$.
\end{corollary}

\begin{proof}
If there are two distinct $x_1,x_2\in I_{M_0}$, then the closed line segment $[x_1,x_2]\subseteq I_{M_0}$, hence $I_{M_0}$ is an interval. By Corollary \ref{cor:closed}, $I_{M_0}$ is closed.
\end{proof}

\subsection{Properties of $R_j(n,\theta)$ and $S_j(n,\theta)$}\label{app:RS}

Recall the parameters in  Table \ref{tab:tab1}. The proofs of the two lemmas below are simple and omitted.

\begin{lemma}
Assume $\sB=\sA$. Then,  the degree of the polynomial $R_j(n,\theta)$ for each $j=\sA,\ldots,{\sA+\sD}$, in $\theta\in\R$ is given by
\begin{align*}
\emph{deg}(R_j(i+n(\sD+1),\theta)) \,\,\,
\begin{cases}
\,\,<n,\quad \text{ if } i<j,\\
\,\,= n,\quad \text{ if }  i=j,\\
\,\, \le n,\quad \text{ if }  i>j,
\end{cases}&\quad  i=\sA,\ldots,{\sA+\sD},
\end{align*}
Furthermore, the  leading coefficient $C_j(n)$ of $R_j(j_n,\theta)$, $j_n=j+n(\sD+1),$ fulfils  $C_j(0)=1$ and
\begin{align*}
C_j(n+1)&
=(-1)^{n +1}\prod_{k=1}^{n+1}\frac1{g_{-1}(j_{k}-1)},\quad n\ge0. 
\end{align*}
In particular, $R_j(j_n,\theta)>0$ for small enough $\theta<0$. 
  \end{lemma}

 \begin{lemma}
Assume $\sG=\sA$. Then,  the degree of the polynomials $S_j(n,\theta)$, $j=\sA,\ldots,{\sA+\sE}$,   in $\theta\in\R$ is 
\begin{align*}
\emph{deg}(S_j(i+n(\sE+1),\theta)) \,\,\,
\begin{cases}
\,\, <n,\quad \text{ if } i<j,\\
\,\,= n,\quad \text{ if }  i=j,\\
\,\, \le n,\quad \text{ if }  i>j,
\end{cases}&\quad  i=\sA,\ldots,{\sA+\sE},
\end{align*}
Furthermore, the  leading coefficient $C_j(n)$ of $S_j(j_n,\theta)$, $j_n=j+n(\sE+1),$ fulfils  $C_j(0)=1$ and
\begin{align*}
C_j(n+1)&
=(-1)^{n +1}\prod_{k=1}^{n+1}\frac1{h_{-1}(j_{k}-1)},\quad n\ge0. 
\end{align*}
In particular, $S_j(j_n,\theta)>0$ for small enough $\theta<0$. 
  \end{lemma}

 \subsection{$M$-irreducible matrices}\label{app:A2}
 
For the development in Section \ref{sec:characK}, we will make use of results from Perron-Frobenius theory for finite and infinite matrices \cite{SENETA,KITCHENS}, in particular \cite[Thm 1.3.2, Thm 7.1.3, Lem 7.1.23]{KITCHENS} and the definition of the Perron value in \eqref{eq:perron}. For any (potentially infinite) $M$-irreducible matrix $A$, let $\lambda_A$ be its Perron value. For two matrices $A$ and $B$ of the same size, we write $A\le B$ if it holds entry-wise. We draw on the following results on the monotonicity of Perron values:
\begin{itemize}
\item[A)] 
Let $S,T$ be two  $M$-irreducible matrices of the same dimension (potentially infinite), such that $0\le S\le T$. Then, 
$0<\lambda_S\le \lambda_T.$
\item[B)]  Let $B\subseteq\N$ be a finite subset, and let  $T(B)$ be the square matrix consisting of the rows and columns  with indices in $B$ of an $M$-irreducible matrix  $T$. If $T(B)$ is $M$-irreducible, then 
$0<\lambda_{T(B)}\le \lambda_T.$ 
\item[C)]  As a consequence, by combining A) and B), if $S$ is $M$-irreducible with the same dimension as $T(B)$, and  $0\le S\le T(B)$, then 
$0<\lambda_S\le \lambda_{T(B)}\le\lambda_T.$
\end{itemize}

\subsection{Irreducible truncations $Q(n)$ of $Q$}
  
  We  prove the existence of an integer $N$, such that $U^n_t=\exp(Q(n) t)$ is $M$-irreducible for all $n\ge N$ and $t>0$. For skip-free processes to the left and to the right, we find the best possible choice of $N$. 

\begin{lemma}\label{lem:pf2simple}
If $\om_-=-1$,  let $N=\sA+\widehat\om_+$, where $\widehat\om_+=\min\{\om\in\Omega_+\colon\si_\om=\sA\}$.  If $\om_+=1$, let  $N=\sA-\widehat\om_-$, where $\widehat\om_-=\max\{\om\in\Omega_-\colon\si_\om+\om\le\sA\}$. In either case,  for $n\ge N$, the truncated matrix $U^n_t=\exp(Q(n) t)$ is $M$-irreducible for all $n\ge N$ and $t>0$. Furthermore, in both cases, for $n<N$, the matrix $U^n_t$ is not $M$-irreducible for any $t>0$. Hence,  the given $N$ is as small as possible.
 \end{lemma}

 The proof is straightforward and therefore  omitted. In both cases of the lemma, $N\le \max(\sB+\sD,\sG+\sE)+1$.  In general, we have the following upper   bound with the inequality reversed. 

\begin{lemma}\label{lem:pf2}
Let $N=\max\{i_\omega\colon \omega\in\Omega\}+\omega_*$. Then,  $N\ge \max(\sB+\sD,\sG+\sE)+1$, and $Q(n)$ is the $q$-matrix of an irreducible finite Markov chain on $\{\sA,\ldots,n\}$ for all $n\ge N$. In particular, the  exponential  matrices $U^n_t=\exp(Q(n) t)$, $n\ge N$, $t>0$,   are positive and $M$-irreducible. 
 \end{lemma}

\color{black}

\begin{proof}
Let $\si_{\max}=\max\{\si_\om\colon\om\in\Omega\}$ and define   $N=\si_{\max} +\omega_*$.     It follows from Table \ref{tab:tab1} that $N>\sB+\sD$ and $N>\sG+\sE$. 

On the set $M_n=\{\sA,\ldots,n\}$, $n\ge N$, any state  can reach any other state in the set without leaving the set. To show this, let  $x,x'\in M_n$, and let $x_0,\ldots,x_m$ be a directed path from $x=x_0$ to $x'=x_m$, such that $\om_\ell=x_{\ell+1}-x_\ell\in\Omega$ and $\lambda_{\om_\ell}(x_\ell)>0$ (such a path exists due to irreducibility of $Q$). We will show there is at least one direct path such that $x_\ell\in M_n$ for all $\ell=0,\ldots,m$. A directed path is taken to imply positive probability of occurrence.

If $x_\ell\in M_n$ for all $\ell=0,\ldots,m$, then the directed path is in $M_n$. If this is not the case, then we postulate the path can   be modified to be in $M_n$. To see this,   let $0\le i\le m-2$ be the first time $x_{i+1}\not \in M_n$, noting that $x_m\in M_n$. Moreover, let $j> i$ be the first time after time  $i$,   a negative jump is made, $\om_j <0$. Modify the sequence of jump vectors   to $\om_0,\ldots,\om_{i-1},\om_j,\om_i,\ldots,\om_{j-1},\om_{j+1},\ldots,\om_{m-1}$, such that the corresponding states are $x_0,x_1,\ldots,x_i\in M_n$, followed by $z_{ij}=x_i+\om_j$ and $z_{ij}+\om_i,\ldots,z_{ij}+\sum_{\ell=i}^{j-1} \om_\ell\ (=x_{j+1})$, $x_{j+2},\ldots,x_m$. Since $\om_j<0$, then $z_{ij}\in M_n$. 

Next, we  verify that the modified directed path has positive probability of occurring. If  $(*)$ $\si_{\max}\le x_i$ and $\si_{\max}\le z_{ij}$, then  by construction,  $\si_{\max}\le z_{ij}<z_{ij}+\om_i<\ldots<z_{ij}+\sum_{\ell=i}^{j-1} \om_\ell$, and the modified sequence of states is in $\N_0+\sA$ and has positive probability of occurring, hence is a directed path.  By assumption, We  $x_i> n-\om_i\ge \si_{\max}$, hence   $z_{ij}\ge n-\om_i+\om_j+1\ge n-\om_*\ge \si_{\max}$,   and the claim $(*)$ follows.

If the modified directed path has further states outside $M_n$, continue iteratively until the modified directed path is in $M_n$. 

 Consequently, $Q (n)$ is a substochastic  $q$-matrix corresponding to a finite irreducible Markov chain. Hence, $ U^n_t=\exp(Q (n) t)$ has all entries positive for all $t>0$ and is therefore $M$-irreducible.
\end{proof}

\color{black}

\subsection{The proof of  Lemma \ref{lem-k}}\label{app:A4}

\begin{proof}[Proof of Lemma \ref{lem-k}]
Let $n\ge N$, such that $U^n_t$ is $M$-irreducible, where $N$ is chosen  as in  Lemma \ref{lem:pf2}.  Recall that $A(n)$ denotes the (possibly infinite dimensional) matrix $A$ confined to column and row indices $\le n$. It follows that   ($*$) $U^n_t\le P_t(n)$ (entry-wise). By definition, the $(i,j)$th entry of $P_t(n)$ for $\sA\le i,j\le n$ is the probability of the chain starting from state $i$, reaching state $j$ at time $t$. In contrast, $U^n_t$ is the probability confined to the paths from $i$ to $j$ within $\{\sA,\ldots,n\}$, and hence potentially may be smaller while by no means can be larger.
Similarly,  ($\diamond$) $U^n_t\le U^\ell_t(n)$ (entry-wise)  for $\ell\ge n$  as the latter might include extra longer paths connecting two states; see also \cite[Prop 2.14]{A91} for a proof of ($*$) and ($\diamond$),  recalling that by assumption in Section \ref{sub:QSD}, the minimal solution is unique, hence the transition matrices $(P_t)_{t\ge0}$ on $\N_0$ is the minimal solution.  

From ($\diamond$) with $\ell=n+1$ and (C) in Appendix \ref{app:A2},  we find  $\mu_t(n)\le \mu_t(n+1)\le 1$ (the latter inequality holds since $U^n_t$ is substochastic), and consequently, $\mu_t(n)\uparrow\mu_t$   as $n\to\infty$ for some real number  $\mu_t\le 1$.  
Combining ($*$) with  (C)  and  Lemma \ref{lem:pf1}   yields:  $\mu_t(n)\le \lambda_t(n)$  and 
$$ \mu_t=\lim_{n\to\infty}\mu_t(n)\le  \lim_{n\to\infty}\lambda_t(n)=\lambda_t.$$
Assume equality does not hold, that is, assume there is $m\ge N$ such that 
\begin{equation}\label{eq:ass}
\mu_t(n)<\lambda_t(m)-\epsilon'
\end{equation}
 for all $n\ge N$ and some $\epsilon'>0$, where $t>0$ is considered fixed. 
We have $U^n_t(m)\to P_t(m)$ (entry-wise) as $n\to\infty$   \cite[Prop  2.14]{A91}, with the same remark as for the reference to the proof of ($*$) and ($\diamond$).
Since the matrices are finite and $M$-irreducible (Lemma \ref{lem:pf2}), then the Perron  value $\mu_t(n,m)$ of $ U^n_t(m)$ (the largest positive eigenvalue)  converges to that of $P_t(m)$, that is, $\mu_t(n,m)\to \lambda_t(m)$ for $n\to\infty$. 
  
Consequently,    by assumption,   \eqref{eq:ass} holds, that is,  $\mu_t(n)<\lambda_t(m)-\epsilon'$, and by argument, for all sufficiently large $n$, 
$$\lambda_t(m)-\epsilon'/2\le \mu_t(n,m)\le \mu_t(n)$$
(for the latter inequality,  apply  Appendix \ref{app:A2},  item (B)). Hence, $ \mu_t=\lambda_t.$
  \end{proof}

\end{document}